\documentclass[11pt,letterpaper]{amsart}

\usepackage{hyperref}
\usepackage{amssymb}
\usepackage[bbgreekl]{mathbbol}
\usepackage{graphicx}
\usepackage{ifthen}
\usepackage{pict2e}
\usepackage{xargs}
\usepackage{xspace}
\usepackage{xcolor}
\usepackage{pgf,tikz}
\usepackage{pgfplots}
\usepackage{environ}
\usepackage{caption}
\usetikzlibrary{arrows}
\usepackage{enumitem}
\usepackage{xifthen}
\usepackage{multicol}
\usepackage{multirow}
\usepackage[margin=2.5cm]{geometry}


\newcounter{dummy}
\makeatletter
\newcommand\myitem[1][]{\item[#1]\refstepcounter{dummy}\def\@currentlabel{#1}}
\makeatother

\makeatletter
\newsavebox{\measure@tikzpicture}
\NewEnviron{scaletikzpicturetowidth}[1]{%
	\def\tikz@width{#1}%
	\begin{lrbox}{\measure@tikzpicture}%
		\BODY
	\end{lrbox}%
	\pgfmathparse{#1/\wd\measure@tikzpicture}%
	\BODY
}
\makeatother

\DeclareSymbolFontAlphabet{\mathbb}{AMSb}

\newcommand{\thistheoremname}{}
\newtheorem*{genericthm*}{\thistheoremname}
\newenvironment{namedthm*}[1]
{\renewcommand{\thistheoremname}{#1}%
	\begin{genericthm*}}
	{\end{genericthm*}}

\newcommand{\arr}[3]{#1 \xrightarrow{#3} #2}

\newcommand{\Bairespace}[1][]{
	\ifthenelse{\equal{#1}{}}{\functions{\N}{\N}}{\functions{#1}{\N}}
}
\newcommand{\bbL}{\mathbb{L}}
\newcommand{\bbX}{\mathbb{X}}

\newcommand{\Cantorspace}[1][]{
	\ifthenelse{\equal{#1}{}}{\functions{\N}{2}}{\functions{#1}{2}}
}

\newcommandx{\concatenation}[2][1 = undefined, 2 = undefined]{
	\ifthenelse{\equal{#1}{undefined}}{{}\smallfrown}{
		\ifthenelse{\equal{#2}{undefined}}{\bigoplus #1}{\bigoplus_{#1} #2}
	}
}

\newcommandx{\functions}[3][3 =]{
	\ifthenelse{\equal{#3}{}}{#2^{#1}}{#2_{#3}^{#1}}
}

\newcommand{\Gzero}[1][]{
	\ifthenelse{\equal{#1}{}}
	{\mathbb{G}_0}
	{\mathbb{G}_{0,n}}
}
\newcommandx{\Hzero}[2][2 = undefined]{
	\ifthenelse{\equal{#2}{undefined}}
	{\mathbb{H}_{#1}}
	{\mathbb{H}_{#1, #2}}
}
\newcommandx{\intersection}[2][1 =, 2 =]{
	\ifthenelse{\equal{#1}{}}{\cap}{
		\ifthenelse{\equal{#2}{}}{\bigcap #1}{{\bigcap_{#1} #2}}
	}
}
\newcommand{\Lzero}[1][]{\ifthenelse{\equal{#1}{}}{\bbL_0}{L_{0, #1}}}
\newcommand{\Lzerospace}[1][]{\ifthenelse{\equal{#1}{}}{\bbX_0}{X_{0, #1}}}

\newcommand{\modulo}[1]{\ (\text{mod } 2)}
\newcommand{\N}{\mathbb{N}}

\newcommandx{\product}[2][1 =, 2 =]{
	\ifthenelse{\equal{#1}{}}{\times}{
		\ifthenelse{\equal{#2}{}}{\prod #1}{{\prod_{#1} #2}}
	}
}

\newcommandx{\sequence}[2][2 = undefined]{
	\ifthenelse{\equal{#2}{undefined}}{(#1)}{
		(#1)_{#2}
	}
}

\newcommandx{\set}[2][2 = undefined]{
	\ifthenelse{\equal{#2}{undefined}}{\{ #1 \}}{
		\{ #1 \suchthat #2 \}
	}
}
\newcommandx{\sets}[3][3 =]{
	\ifthenelse{\equal{#3}{}}{[#2]^{#1}}{[#2]^{#1}_{#3}}
}

\newcommand{\suchthat}{\mid}

\renewcommand{\restriction}[2]{#1 {\upharpoonright} #2}

\newcommandx{\union}[2][1 =, 2 =]{
	\ifthenelse{\equal{#1}{}}{\cup}{
		\ifthenelse{\equal{#2}{}}{\bigcup #1}{{\bigcup_{#1} #2}}
	}
}

\newtheorem{theorem}{Theorem}[section]
\newtheorem{lemma}[theorem]{Lemma}

\newtheorem{claim}[theorem]{Claim}
\newtheorem{corollary}[theorem]{Corollary}
\newtheorem{proposition}[theorem]{Proposition}

\newtheorem{definition}[theorem]{Definition}
\newtheorem{example}[theorem]{Example}
\newtheorem{remark}[theorem]{Remark}

\numberwithin{equation}{section}

\newcommand{\om}{\mathbb{N}}
\newcommand{\omm}{[\mathbb{N}]^\mathbb{N}}

\newcommand{\bd}{\begin{definition}}
	\newcommand{\ed}{\end{definition}}

\DeclareMathOperator{\supp}{supp}

\DeclareMathOperator{\dist}{dist}
\DeclareMathOperator{\didistance}{didist}

\newcommand{\distance}[3]{\ifthenelse{\isempty{#3}}{\dist(#1,#2)}{\dist^{#3}(#1,#2)}}
\newcommand{\didist}[3]{\ifthenelse{\isempty{#3}}{\didistance(#1,#2)}{\didistance^{#3}(#1,#2)}}
\newcommand{\digraph}[3]{\ifthenelse{\equal{#1}{b}}{\mathbb{#2}_{#3}}
	{{#2}_{#3}}}
\newcommand{\linegraph}[3]{\ifthenelse{\equal{#1}{b}}{\mathbb{#2}_{#3}}
	{#2_{#3}}}

\newcommand{\underlyingspace}[3]{\ifthenelse{\equal{#1}{b}}{\mathbb{#2}_{#3}}
	{#2_{#3}}}
\newcommand{\distanceset}[2]{\ifthenelse{\isempty{#2}}{D(#1)}{D^{#2}(#1)}}

\pgfplotsset{soldot/.style={color=blue,only marks,mark=*}}
\usetikzlibrary{math}
\usetikzlibrary{arrows.meta}
\usetikzlibrary{shapes,decorations}
\usetikzlibrary{decorations.pathmorphing}
\usetikzlibrary{math}
\usetikzlibrary{arrows.meta}
\usetikzlibrary{shapes,decorations}
\usetikzlibrary{decorations.pathmorphing}
\usetikzlibrary{calc}
\definecolor{pastelred}{rgb}{1.0, 0.41, 0.38}
\definecolor{pastelblue}{rgb}{0.52, 0.63, 0.94}
\definecolor{pastelyellow}{rgb}{0.99, 0.99, 0.59}
\definecolor{pastelgreen}{rgb}{0.47, 0.87, 0.47}
\definecolor{pastelorange}{rgb}{1.0, 0.7, 0.28}

\usepackage{tikz-cd}

\DeclareEmphSequence{\bfseries, \mdseries}

\usepackage{framed}
\definecolor{shadecolor}{named}{lightgray}

\newif\ifold
\oldtrue
\oldfalse

\title[Non-hypersmoothness and cohomology]{Non-hypersmoothness of commuting functions and Borel cohomology}

\author{Bal\'azs Bursics}

\address{E\"otv\"os Lor\'and University, Institute of Mathematics, P\'azm\'any P\'eter stny. 1/C, 1117 Budapest, Hungary}
\email{bursicsb@gmail.com}

\author{Anett Imolay-Kocsis}
\address{E\"otv\"os Lor\'and University, Institute of Mathematics, P\'azm\'any P\'eter stny. 1/C, 1117 Budapest, Hungary}

\email{sakkboszi@gmail.com}
\address{E\"otv\"os Lor\'and University, Institute of Mathematics, P\'azm\'any P\'eter stny. 1/C, 1117 Budapest, Hungary}
\author{Clark Lyons}

\email{clark2718@gmail.com}
\address{E\"otv\"os Lor\'and University, Institute of Mathematics, P\'azm\'any P\'eter stny. 1/C, 1117 Budapest, Hungary}
\author{Zolt\'an Vidny\'anszky}

\email{zoltan.vidnyanszky@ttk.elte.hu}

\begin{document}

	\begin{abstract}
		The aim of this note is to construct two commuting Borel functions that generate a Borel equivalence relation, which is not hypersmooth. This is done by showing that certain coloring problems can be solved if the underlying equivalence relation is hypersmooth, and this leads to the investigation of Borel cohomology and dimension. The examples for which the coloring problems are unsolvable come from Ramsey theory. The construction naturally generalizes to finite families of commuting functions and non-hyper-hyper-$\dots$smoothness.
	\end{abstract}
	\maketitle
	\section{Introduction}
	Understanding hyperfiniteness is one of the central open problems of descriptive set theory \cite{kechris2024theory,doughertyjacksonkechris}. A very significant body of research has been devoted to identifying the situations in which structural properties of Borel graphs imply their hyperfiniteness (see, e.g., \cite{GaoJackson,AsymptoticDim,GMRS26,BY25}). Recently, numerous papers have considered the question of whether commuting countable-to-$1$ Borel functions generate a hyperfinite equivalence relation. For example, Shinko, Weilacher, and Yu \cite{SWY26} have shown that this is the case when the functions are bounded-to-$1$. A parallel result has been established by Gao, Hu, and Zou \cite{GHZ26} isolating conditions implying finite asymptotic dimension, similar to the one-dimensional case by Greb\'ik-Higgins \cite{grebik2024complexity}.
	
	In this note we present some evidence that the answer is negative, and resolve the natural modification of the question in the case when the functions are not assumed to be countable-to-$1$. Our results complement the recent work of Schneider \cite{Schneider26}, who has shown that the $\N^2$ action on $2^{\mathbb{N}^2}$ is hypersmooth. The main observations are as follows: 
	\begin{enumerate}
		\item there exists a non-trivial cohomology theory for Borel equivalence relations respecting Borel reducibility of CBERs,
		\item this implies that there are locally checkable labeling problems that admit a solution under hyperfiniteness,
		\item for Ramsey-theoretic reasons, there are $d$ many commuting functions, on which these cannot be solved, in particular, they have non-trivial $d$-dimensional Borel cohomology.
	\end{enumerate}
	
	Recall that a Borel equivalence relation is \emph{$d$-hyperselective ($d$-hypersmooth)} if it is the countable increasing union of $(d-1)$-hyperselective ($(d-1)$-hypersmooth) BERs, where $0$-hyperselectivity ($0$-hypersmoothness) just means selectivity (smoothness). Let $A$ be a Borel abelian group, in the theorem below $\dim(E,A)$ denotes the \emph{cohomological dimension} of the Borel equivalence relation $E$ (see Definition \ref{d:cohom}). The main result is the following.
	\begin{theorem}
		\label{t:mainintro}
		If $E$ is $d$-hyperselective, then for every $A$ we have $\dim(E,A) \leq d$. For each $d \geq 1$ there exist $d$-many commuting Borel functions $f_1,\dots,f_d$ so that $\dim(E_{f_1,\dots,f_d},\mathbb{Z})=d$, in particular, $E_{f_1,\dots,f_d}$ is not $(d-1)$-hyperselective. For these functions, this implies that the equivalence relations are not $(d-1)$-hypersmooth. Moreover, $E_{f_1,\dots,f_d} \not \leq_B E_{f_1,\dots,f_{d-1}}$ holds for all $d$.
	\end{theorem}
	
	This theorem is a consequence of more general results, see Corollaries \ref{c:hyperselectivesmalldimension}, \ref{c.dim_commuting_internal_lower bound}, and \ref{c.dim_commuting functions_upper bound}, Theorems \ref{t:smoothtoselective} and \ref{th.non-reducibility}, and Section \ref{sec:examples}. Very recently, independently, some of the examples included in this write-up have been constructed by Wang \cite{wang} for the case $d=2$, using different proof methods. 
	
	Our proofs rely on several ideas already present in the literature: a version of the LCL mentioned above appears in the work of Feldman and Moore \cite{FM77}, the idea of Borel cohomology is in Hart's thesis \cite{Hart12} and is attributed to Matui, and the whole construction is similar to the measure-theoretic $\ell^2$ theory of Gaboriau \cite{gaboriau}.
	
	\medskip
	
	\noindent{\sc Roadmap.} In Section \ref{sec:prel} we summarize (mostly standard) background we need. In Section \ref{sec:toy} we present a simplified version of some of the main observations. Then in Sections \ref{sec:cohomology} and \ref{sec:commuting} we build our tools for Borel cohomolgy and apply it to construct $d$ many freely commuting Borel functions whose equivalence relation is not $(d-1)$-hypersmooth. Section \ref{sec:compcoh} contains actual computations of cohomologies and in Section \ref{sec:separating} we show that cohomological dimension can be used to separate equivalence relations under Borel reduction. Finally, in Section \ref{sec:examples} we list a number of uncountable examples and potentially interesting countable ones.

	\medskip
	
	\noindent {\sc AI Disclosure.} We have used GPT-6 to obtain some of these results and to proofread the write-up: the two significant AI inputs are the construction of the LCL (after prompting it to construct a coloring using the assumption of treeability), essentially from Feldman-Moore \cite{FM77}, and to use Matui's result in Hart's thesis \cite{Hart12} (after prompting it to construct the coloring directly from hyperfiniteness). The Ramsey strategy and the construction of the functions predated serious publicly available models, and the idea to use treeings as the source of coloring, as well as working out the theory of Borel cohomology are due to the authors. 
	
	\medskip
	
	\noindent {\sc Acknowledgements.} We are very grateful to Márton Borbényi, Edward Hou, András Imolay, Petr Naryshkin, Scott Schneider, Forte Shinko, and Felix Weilacher for helpful discussions on the topic. The authors were supported by the ERC COG grant Define (No. 101231345).
	Views and opinions expressed are however those of the author(s) only and
	do not necessarily reflect those of the European Union or the European
	Research Council Executive Agency.

	\section{Notation and preliminaries}
	
	\label{sec:prel}
	
	\subsection{Commuting Borel functions}
	
	Fix Borel functions $f,g:X\to X$ on a standard Borel space $X$. We say that $f$ and $g$ \textbf{commute} if $f\circ g=g\circ f$. We say that $f$ and $g$ \textbf{freely commute} if they commute and for any $x\in X$, the forward orbit function $(i,j)\mapsto f^i(g^j(x))$ from $\mathbb{N}^2$ to $X$ is injective.
	
	We will consider the orbit graph $G_{f,g}$ which has vertex set $X$ and a directed edge from each $x$ to $f(x)$ and $g(x)$. Note that the set of directed edges is Borel as a subset of $X\times X$. Let $E_{f,g}$ be the connectedness relation of $G_{f,g}$. 
	
	\begin{lemma}\label{commtoborel}
		If $f$ and $g$ are commuting Borel functions then $$(x,y)\in E_{f,g}\iff\exists i,\ \exists j,\ \exists k,\ \exists l,\ f^i(g^j(x))=f^k(g^l(y))$$ so $E_{f,g}$ is Borel.
	\end{lemma}
	
	\begin{proof}
		The relation defined by the right hand side is a symmetric, reflexive subset of $E_f,g$ which contains $G_{f,g}$, so we only need to prove that it is transitive. But if $$f^i(g^j(x))=f^k(g^l(y))\quad\text{and}\quad f^{i'}(g^{j'}(y))=f^{k'}(g^{l'}(z))$$ then by commutativity of $f$ and $g$, $$f^{i+i'}(g^{j+j'}(x))=f^{k+i'}(g^{l+j'}(y))\quad\text{and}\quad f^{i'+k}(g^{j'+l}(y))=f^{k'+k}(g^{l'+l}(z)),$$ and so $$f^{i+i'}(g^{j+j'}(x))=f^{k'+k}(g^{l'+l}(z)),$$ which verifies transitivity.
	\end{proof}
	
	This characterization of $E_{f,g}$ allows us to pick for any $(x,y)\in E_{f,g}$ a walk $W(x,y)\in\text{walk}(G_{f,g})\subseteq(G_{f,g}\cup G_{f,g}^\text{rev})^{<\mathbb{N}}$ in $G_{f,g}$ by choosing $i,j,k,l$ minimally and then walking forwards then backwards along the functions.
	
	\begin{corollary}\label{walkborel}
		If $f$ and $g$ are commuting Borel functions on $X$ then there is a Borel function $W:E_{f,g}\to\text{walk}(G_{f,g})$ such that for any $(x,y)\in E_{f,g}$, we have that $W(x,y)$ is a walk in the graph $G_{f,g}$ from $x$ to $y$.
	\end{corollary}
	
	If $f$ and $g$ freely commute, then we define the \textbf{canonical cocycle} $\Phi:E_{f,g}\to\mathbb{Z}^2$ by $$\Phi(x,y)=(i-k,j-l)$$ where $i,j,k,l$ are such that $$f^i(g^j(x))=f^k(g^l(y)).$$
	
	\begin{lemma}\label{canoncocyclewelldefined}
		If $f$ and $g$ are freely commuting Borel functions, then the canonical cocycle is a well-defined Borel function.
	\end{lemma}
	
	\begin{proof}
		Suppose $(x,y)\in E_{f,g}$ and that $i,j,k,l,i',j',k',l'$ are such that $$f^i(g^j(x))=f^k(g^l(y))=p\quad\text{and}\quad f^{i'}(g^{j'}(x))=f^{k'}(g^{l'}(y))=q.$$ We will show that $(i-k,j-l)=(i'-k',j'-l')$. Since $(p,q)\in E_{f,g}$ we have that there exists $a,b,c,d$ such that $f^a(g^b(p))=f^c(g^d(q))$. Applying this to the above gives $$f^{i+a}(g^{j+b}(x))=f^{i'+c}(g^{j'+d}(x))\quad\text{and}\quad f^{k+a}(g^{l+b}(y))=f^{k'+c}(g^{l'+d}(y)).$$ The injectivity of the forward orbits gives that $$(i+a,j+b)=(i'+c,j'+d)\quad\text{and}\quad(k+a,l+b)=(k'+c,l'+d).$$ Subtracting these yields $(i-k,j-l)=(i'-k',j'-l')$. 
	\end{proof}
	
	The above lemmas generalize to any finite or countably infinite family of (freely) commuting Borel functions. Notice that for a family of $d$-many functions we say that they freely commute, if the forward orbit map $(i_1,\ldots, i_d)\mapsto f_1^{i_1}\circ\ldots\circ f_d^{i_d}(x)$ from $\mathbb{N}^d$ to $X$ is injective.
	
	\subsection{Smoothness and Selectivity}
	
	If $X$ is a standard Borel space and $E$ is a Borel equivalence relation on $X$, we say that $E$ is \textbf{smooth} if there exists a Borel function $F:X\to 2^\omega$ such that $(x,y)\in E\iff F(x)=F(y)$. We say that $E$ is \textbf{selective} if there exists a Borel set $t\subseteq X$ such that $t$ contains exactly one element from every $E$-class. Call such a set $t$ a \textbf{transversal} for $E$. Every selective Borel equivalence relation is smooth, but not every smooth Borel equivalence relation is selective.
	
	We call a Borel equivalence relation $E$ on $X$ \textbf{hypersmooth} if $E=\bigcup_n E_n$ is an \textit{increasing} union of smooth Borel equivalence relations. Similarly, we call $E$ \textbf{hyperselective} if $E$ is an increasing union of selective Borel equivalence relations. The requirements that the union is increasing and that each of the $E_n$ are themselves equivalence relations are critical.
	
	These are stages $0$ and $1$ of a transfinite hierarchy. In general we say that $E$ is $0$-hypersmooth if $E$ is smooth and for $0<\alpha<\omega_1$, $E$ is $\alpha$-hypersmooth if it is a countable increasing union $E=\bigcup_n E_n$ where each $E_n$ is $\alpha_n$-hypersmooth for some $\alpha_n<\alpha$. The notion of an $\alpha$-hyperselective Borel equivalence relation is defined analogously.
	
	\subsection{Ramsey space}
	
	The main standard Borel space of interest in this paper is the \textbf{Ramsey space} $[\mathbb{N}]^\mathbb{N}$ of all infinite subsets of $\mathbb{N}$. This is a dense $G_\delta$ subset of the compact metric space $2^\mathbb{N}$ of all subsets of $\mathbb{N}$, hence the subspace topology on $[\mathbb{N}]^\mathbb{N}$ is Polish.
	
	We identify $x=\{x_0,x_1,\ldots\}\subseteq\mathbb{N}$ with its increasing enumeration $n\mapsto x_n$ where $x_0<x_1<\ldots$. And for any infinite $x\subseteq\mathbb{N}$ we will consider its \textbf{Ramsey cube} $[x]^\mathbb{N}$, the set of all infinite subsets of $x$. The principle theorem in the study of $[\mathbb{N}]^\mathbb{N}$ as a standard Borel space is the following.
	
	\begin{theorem}[Galvin-Prikry]\label{Galvin-Prikry}
		If $F:[\mathbb{N}]^\mathbb{N}\to\{0,1,\ldots,k-1\}$ is a Borel function to a finite discrete space, then there exists $x\in[\mathbb{N}]^\mathbb{N}$ such that $F$ is constant when restricted to the Ramsey cube $[x]^\mathbb{N}$.
	\end{theorem}
	
	Repeated applications of the above theorem along a fusion sequence yield the following.
	
	\begin{corollary}[Louveau-Simpson]\label{Louveau-Simpson}
		If $F:[\mathbb{N}]^\mathbb{N}\to2^\N$ is a Borel function to the Cantor space, then there exists $x\in[\mathbb{N}]^\mathbb{N}$ such that $F$ is uniformly continuous when restricted to the Ramsey cube $[x]^\mathbb{N}$.
	\end{corollary}
	
	The uniform continuity in the above corollary is in terms of the metric that $[x]^\mathbb{N}$ inherits as a subspace of $2^x$.

	\subsection{Hypersmoothness, Hyperselectivity, and Treeability}
	
	In this subsection, we record some classical facts related to hypersmoothness, hyperselectivity, and  treeability of Borel equivalence relations. Proofs are included in order to make our argument self-contained.
	
	We say that a Borel equivalence relation $E$ on $X$ is \textbf{treeable} if there exists a Borel graph on $X$ with edge set $T\subseteq E$ such that the connectedness relation of $T$ is $E$ and $T$ is acyclic. We call $T$ a \textbf{treeing} of $E$.
	
	\begin{lemma}\label{hyperselectiveimpliestreeable}
		If $E$ is hyperselective, then $E$ is treeable.
	\end{lemma}
	
	\begin{proof}
		Let $E_0,E_1,\ldots$ be an increasing sequence of selective equivalence relations with union $E$. For each $n$ let $t_n$ be a Borel transversal for $E_n$ such that $t_{n+1}\subseteq t_n$. Let $$T_0=\{(x,y)\in E_0:x\in t_0\}.$$ Then $T_0$ is a Borel treeing of $E_0$. For $n\geq1$ let $$T_n=\{(x,y)\in E_n:x\in t_n\text{ and }y\in t_{n-1}\}.$$ Then for each $n$ the graph $T_0\cup T_1\cup\ldots\cup T_n$ is a Borel treeing of $E_n$ and $T=\bigcup_n T_n$ is a Borel treeing of $E$.
	\end{proof}
	
	\begin{remark}
		In the case of the above lemma that $E$ is a CBER which is the connectedness relation of a Borel graph $G$, we can take $T$ to be a subgraph of $G$.
	\end{remark}
	
	The following canonization result for Borel functions on the Ramsey space shows that any smooth relation is selective on a Ramsey cube. We will also use it to show that Borel reductions take a particularly nice form when restricted to a cube.
	
	\begin{lemma}\label{canonization lemma}
		For any countable family of Borel maps $h_i:[\mathbb{N}]^\mathbb{N}\to2^\mathbb{N}$, there is a cube $C=[x]^\mathbb{N}$ such that $h_i(C)$ is Borel and $h_i|_C$ has a Borel right inverse for all $i$.
	\end{lemma}
	
	\begin{proof}
		Let $h:[\mathbb{N}]^\mathbb{N}\to(2^{\mathbb{N}})^\mathbb{N}$ be the Borel function defined by $h(x)=(h_i(x))_{i\in\mathbb{N}}$. By the Louveau-Simpson theorem, there is a cube $C=[x]^\mathbb{N}$ such that $h|_C$ is uniformly continuous. Thus $h_i|_C$ is uniformly continuous and extends to a continuous function $\overline{h}_i:2^x\to2^\mathbb{N}$ for all $i$. Each image $\overline{h}_i(2^x)$ is compact and has a Borel right inverse map by compact uniformization. Modification on the countable set $2^x\setminus [x]^\mathbb{N}$ yields the desired conclusion.
	\end{proof}
	
	\begin{theorem}\label{t:smoothtoselective}
		For $\alpha<\omega_1$, if $E$ is a Borel equivalence relation on $[\mathbb{N}]^\mathbb{N}$ which is $\alpha$-hypersmooth, then there is a cube $C$ such that $E|_C$ is $\alpha$-hyperselective.
	\end{theorem}
	
	\begin{proof}
		Let $E$ be a Borel equivalence relation on $[\mathbb{N}]^\mathbb{N}$ which is $\alpha$-hypersmooth. We recursively construct countable sets $\mathcal{A}_n$ of Borel equivalence relations on $[\mathbb{N}]^\mathbb{N}$ for $n\in\mathbb{N}$ such that
		\begin{itemize}
			\item $\mathcal{A}_0=\{E\}$
			\item If $F\in\mathcal{A}_n$ is $\beta$-hypersmooth with $\beta$ minimal and $\beta>0$, then there is a sequence of Borel equivalence relations $F_k\in\mathcal{A}_{n+1}$ such that each $F_k$ is $\beta_k$-hypersmooth for some $\beta_k<\beta$ and $F=\bigcup_kF_k$ is an increasing union.
		\end{itemize}
		Let $\mathcal{A}=\bigcup_n\mathcal{A}_n$. The set $\mathcal{A}$ is countable, and any smooth $F\in\mathcal{A}$ is witnessed by a Borel function $h:[\mathbb{N}]^\mathbb{N} \to 2^\N$. By the previous lemma there is a cube $C$ such that $F|_C$ is selective for any smooth $F\in\mathcal{A}$. By transfinite induction on $\beta$ we have that if $F\in\mathcal{A}$ is $\beta$-hypersmooth, then $F|_C$ is $\beta$-hyperselective.
	\end{proof}

	\section{A toy version}

	\label{sec:toy}
	In this section we present a simpler, weaker combinatorial version of the argument, which we still find illustrative. If $f,g:X \to X$ are freely commuting functions, then a labeling of the edges of the graph $G_{f,g}$ is called \textbf{uneven} if it sums to $1$ mod $2$ around every unit square (i.e., square of the form $x,f(x),g(x),f(g(x)$).
	
	\begin{theorem}
		\label{t:toy} Assume that $f,g:X \to X$ are freely commuting Borel functions such that the generated equivalence relation $E_{f,g}$ is hyperfinite. Then there is a Borel uneven edge coloring $c:G_{f,g}\to\{0,1\}$.
		
	\end{theorem}
	The idea is that we would like to construct the edge coloring utilizing the existence of a subtreeing of the graph $G_{f,g}$, which of course follows from its hyperfiniteness. Now, the main feature of a treeing is that, given an edge $e$ in $G_{f,g}$, it replaces it with a path $p_e$, where the path must have the property that if we walk along $p_{x,f(x)}$ and then $p_{f(x),gf(x)}$, we use the same edges as in the walk on $p_{x,g(x)}$ and then $p_{g(x),fg(x)}$. Thus, if we associate some suitable invariants to these paths, they must obey this rule. If the invariant can take into account the directions, then it yields symmetry breaking. The below invariant $\varphi$ was suggested by GPT-6, and essentially is already contained in Feldman-Moore \cite{FM77}. 
	\begin{proof}
		Since $E_{f,g}$ is hyperfinite, there exists a Borel treeing $T \subseteq G_{f,g}$. From the perspective of a point $x$, color alternately the $f$-components with $0$ and $1$, more precisely, if $e \in G_f$, let $\varphi_0(x,e)=i+j \mod 2, $ where $i$ and $j$ are such that $g^i(x)E_{G_f}g^j(y)$ for any of $y \in e$. Since $f$ and $g$ freely commute, this is well-defined and Borel. 
		
		Now, define a map $\varphi$ associating to each $x$ and path $p$ in $T$ in $x$'s component an element of $\mathbb{Z}/2\mathbb{Z}$ as follows. Let   
		\[\varphi(x,p)=\big|\{e \in p \cap G_f: \varphi_0(x,e)=1\}\big|\mod 2.\]
		Note that for all $x$ and $p$ in the component of $x$ we have 
		\begin{equation}    
		\label{eq:first}      
		\varphi(f(x),p)=\varphi(x,p),     
		\end{equation}
		and if $p$ contains oddly many $G_f$ edges, then
		\begin{equation}  
		\label{eq:second}        
		\varphi(g(x),p)=\varphi(x,p)+1. 
		\end{equation}
		
		Finally, let \[c(x,f(x))=\varphi(x,p_{x \to f(x)})\quad \text{and} \quad c(x,g(x))=\varphi(x,p_{x \to g(x)}),\]
		where $p_{y \to z}$ denotes the injective path in $T$ from $y$ to $z$. 
		
		We show that $c$ is an uneven coloring. Indeed, by the definition of $c$ and equations \eqref{eq:first} and \eqref{eq:second} this yields 
		\[c(x,f(x))+c(x,g(x))+c(g(x),fg(x))+c(f(x),gf(x))=\]
		\[ \varphi(x,p_{x \to f(x)})+ \varphi(x,p_{x \to g(x)})+\varphi(g(x),p_{g(x) \to fg(x)})+\varphi(f(x),p_{f(x) \to gf(x)})=\]
		\[ \varphi(x,p_{x \to f(x)})+ \varphi(x,p_{x \to g(x)})+\varphi(x,p_{g(x) \to fg(x)})+1+\varphi(x,p_{f(x) \to gf(x)})=1,\]
		where the last equality uses the fact that the walks $p_{x \to f(x)},p_{f(x) \to gf(x)}$ and  $p_{x \to g(x)},p_{g(x) \to fg(x)}$ go through the same edges evenly many times. 
	\end{proof}
	
	\begin{proposition}\label{hyperfinitetopartition}
		\label{p:partition} Assume that $f,g:X \to X$ are freely commuting Borel functions and that $E_{f,g}$ is hyperfinite. Then there is a Borel $E_{f,g}$-invariant partition of $X$ into three pieces $A,B,C$, so that $\chi_B(\restriction{G_f}{A}) \leq 2$, $\chi_B(\restriction{G_g}{B}) \leq 2$, and $\chi_B(\restriction{G_f}{C}),\chi_B(\restriction{G_g}{C}) \leq 3$.
		
	\end{proposition}
	\begin{proof}
		Observe first that it suffices to show that for any such $f$ and $g$ there exists a Borel partition into invariant pieces $D$ and $E$, so that $G_f$ admits a Borel $3$-coloring on $D$, while $G_g$ admits a Borel $2$-coloring on $E$: indeed, let $B=E$, and apply the same statement on $D$ with the roles of $f$ and $g$ reversed to obtain $A$ and $C$. 
		
		Now consider the coloring $c$ from Theorem \ref{t:toy}, and let $c^*(x)=(c(x,f(x)),c(x,g(x)))$. Let $D$ be the set of those elements $x$, so that there are infinitely many $j$s with the value $c^*(f^{i}g^j(x))$, does not stabilize as $i \to \infty$, and $E$ its complement. We check that this partition works. 
		
		Clearly, $D$ and $E$ are invariant under $E_{f,g}$. To see that $\chi_B(\restriction{G_f}{D}) \leq 3$, it suffices to produce a Borel set $D'$ so that for every $x\in D$ the forward $f$ orbit of $x$ intersects both $D'$ and its complement (see \cite{todorvcevic2021complexity,grebik2024complexity}). We can pick for every $x \in D$ the minimal $j$, so that the $c^*$ coloring does not stabilize along $f^i{g^j(x)}$, and by commutativity, copy this onto $x$'s $f$ orbit, yielding a coloring $d$ nowhere stabilizing along $f$. Let $D'=\{x:d(x) \text{ is equal to the minimal infinitely often occurring value on $(f^{i}(x))_i$}\}$, this clearly works.
		
		Now we color $E$. For any $x \in E$, there exists a minimal $j_x \geq 0$, such that for all $j \geq j_x$, the color $c^*$ along $(f^ig^{j}(x))_i$ stabilizes. Let \[e(x)=\lim_{i \to \infty} c(f^ig^{j_x}(x),f^{i+1}g^{j_x}(x))+j_x \mod 2.\]
		We claim that this is a $2$-coloring of $G_g$. Indeed, note that if $j_x>0$ then $j_{g(x)}=j_x-1$ so $g^{j_x}(x)=g^{j_{g(x)}}g(x)$, hence $e$ properly colors $x$ and $g(x)$. Now, if $j_x=0$, 
		then $j_{g(x)}=0$ as well, and both the values $\lim_{i \to \infty} c^*(f^{i}(x))$, and $\lim_{i \to \infty} c^*(f^ig(x))$ exist. Observe that, since $c$ was uneven, it must be the case that \[1=\lim_{i \to \infty} (c(f^{i}(x),ff^i(x))+c(f^{i}(x),gf^i(x))+\]\[c(ff^{i}(x),gff^{i}(x))+c(gf^{i}(x),fgf^{i}(x)))=\]
		\[\lim_{i \to \infty} (c(f^{i}(x),f^{i+1}(x))+c(f^{i}(x),gf^i(x))+\]\[c(f^{i+1}(x),gf^{i+1}(x))+c(f^{i}g(x),f^{i+1}g(x)))=e(x)+e(g(x)),\]
		where the two summands in the middle cancel by the stabilization of $c^*$ along $f$.  
	\end{proof}
	
	As we will see later, a similar argument can be used to show that hypersmoothness of commuting functions implies the existence of Borel uneven edge colorings, if the functions are of sufficiently nice form. Let us present our original examples in the uncountable case, which fail to have such a coloring.
	
	\begin{example}\label{ex.shiftA}
		Let $A:\omm\rightarrow\omm$ denote the following function:
		\begin{equation*}
		A(x)_n=x_{x_n+n}
		\end{equation*}
		and $S$ denote the shift, i.e., $S(x)=x \setminus \{\min \ x\}.$

	\end{example}
	
	\begin{claim}
		\label{cl:AScoloring}
		$S$ and $A$ freely commute. $G_{S,A}$ does not have an uneven Borel coloring.
	\end{claim}
	\begin{proof}
		Free commutation is not hard to check, see Proposition \ref{pr:free}. So assume that $e$ is such an edge coloring. By coloring vertices using their out-edge colors and using the Galvin--Prikry theorem, there is an $x$, so that $e(x,S(x))=e(A(x),S(A(x)))$ and $e(x,A(x))=e(S(x),A(S(x))),$ contradicting the assumption of unevenness. \end{proof}

	\section{Cohomology of Borel Equivalence Relations}
	
	\label{sec:cohomology}
	
	We can consider a Borel equivalence relation $E$ as a simplicial complex with a simplex for \textit{any} tuple of related points. Each equivalence class is therefore contractible to a point, although it may not be possible to uniformly contract each orbit in a definable way if $E$ is not selective. The Borel cohomology groups of $E$ witness this failure of definable contractibility.
	
	\subsection{Borel chain groups}The following are ``Borel versions'' of some basic notions in homological algebra.
	
	\begin{definition}
		\ 
		
		\begin{enumerate}
			\setcounter{enumi}{-1}
			\item A \textbf{Borel chain complex} $C_\bullet$ is a sequence of abelian groups $C_n$ for $n\geq0$ with group homomorphisms $\partial_n:C_n\to C_{n-1}$ satisfying $\partial_{n-1}\circ\partial_n=0$ for any $n\geq1$ such that each $C_n$ is a standard Borel space, the group operations are Borel, and the boundary maps $\partial_n$ are Borel.
			\[
			\begin{tikzcd}[row sep=3em, column sep=4.5em]
			C_0
			& C_1 \arrow[l, "\partial_1"']
			& C_2 \arrow[l, "\partial_2"']
			& C_3 \arrow[l, "\partial_3"']
			& \cdots \arrow[l, "\partial_4"']
			\end{tikzcd}
			\]
			\item A \textbf{Borel chain map} $a_\bullet:C_\bullet\to D_\bullet$ is a sequence of Borel group homomorphisms $a_n:C_n\to D_n$ for $n\geq0$ such that $\partial_n\circ a_n=a_{n-1}\circ\partial_n$ for any $n\geq1$.
			\[
			\begin{tikzcd}[row sep=3em, column sep=4.5em]
			C_0 \arrow[d, "a_0"]
			& C_1 \arrow[l, "\partial_1"'] \arrow[d, "a_1"]
			& C_2 \arrow[l, "\partial_2"'] \arrow[d, "a_2"]
			& C_3 \arrow[l, "\partial_3"'] \arrow[d, "a_3"]
			& \cdots \arrow[l, "\partial_4"'] \\
			D_0
			& D_1 \arrow[l, "\partial_1"']
			& D_2 \arrow[l, "\partial_2"']
			& D_3 \arrow[l, "\partial_3"']
			& \cdots \arrow[l, "\partial_4"']
			\end{tikzcd}
			\]
			\item A \textbf{Borel chain homotopy} $s_\bullet$ between Borel chain maps $a_\bullet,b_\bullet:C_\bullet\to D_\bullet$ is a sequence of Borel group homomorphisms $s_n:C_n\to D_{n+1}$ for $n\geq0$ such that $$b_n-a_n=\partial_{n+1}\circ s_n+s_{n-1}\circ\partial_n$$ for $n\geq 0$. By convention $s_{-1}=0$. If such an $s_\bullet$ exists, we say $a_\bullet$ and $b_\bullet$ are \textbf{Borel chain homotopic} and write $a_\bullet\simeq b_\bullet$.
			\[
			\begin{tikzcd}[row sep=3em, column sep=4.5em]
			C_0 \arrow[d, shift right, "a_0"'] \arrow[d, shift left, "b_0"]
			\arrow[dr, "s_0"']
			& C_1 \arrow[l, "\partial_1"']
			\arrow[d, shift right, "a_1"'] \arrow[d, shift left, "b_1"]
			\arrow[dr, "s_1"']
			& C_2 \arrow[l, "\partial_2"']
			\arrow[d, shift right, "a_2"'] \arrow[d, shift left, "b_2"]
			\arrow[dr, "s_2"']
			& C_3 \arrow[l, "\partial_3"']
			\arrow[d, shift right, "a_3"'] \arrow[d, shift left, "b_3"]
			& \cdots \arrow[l, "\partial_4"'] \\
			D_0
			& D_1 \arrow[l, "\partial_1"']
			& D_2 \arrow[l, "\partial_2"']
			& D_3 \arrow[l, "\partial_3"']
			& \cdots \arrow[l, "\partial_4"']
			\end{tikzcd}
			\]
		\end{enumerate}
	\end{definition}
	
	Borel equivalence relations and their homomorphisms provide natural examples of the above objects.
	
	\begin{enumerate}
		\setcounter{enumi}{-1}
		\item Let $E$ be a Borel equivalence relation on $X$. Denote $$E^{(n)}=\{(x_0,\ldots,x_n)\in X^{n+1}:\forall i,\ \forall j,\ x_iEx_j\}.$$ Let $C_n(E)$ be the free abelian group generated by $E^{(n)}$, which we call the group of \textbf{$n$-chains} of $E$. These abelian groups have a natural Borel structure and form a Borel chain complex with the boundary maps $\partial_n:C_n(E)\to C_{n-1}(E)$ defined by $$\partial_n(x_0,\ldots,x_n)=\sum_{i=0}^n(-1)^i\cdot(x_0,\ldots,\hat{x}_i,\ldots,x_n)$$ where the symbol $\hat{x}_i$ indicates that $x_i$ is missing from the tuple. This defines $\partial_n$ on a basis of the abelian group $C_n(E)$, so $\partial_n$ extends uniquely to a homomorphism defined on all of $C_n(E)$. The maps $\partial_n$ are Borel and satisfy $\partial_{n-1}\circ\partial_n=0$ by a classical calculation. Thus $C_\bullet(E)$ is a Borel chain complex.
		\item Let $E$ and $F$ be Borel equivalence relations on $X$ and $Y$ respectively. If $g:X\to Y$ is a Borel map which is a homomorphism in the sense that $xEy\implies g(x)Fg(y)$, then the \textbf{induced Borel chain map} $g_*:C_\bullet(E)\to C_\bullet(F)$ is given by $$g_*(x_0,\ldots,x_n)=(g(x_0),\ldots,g(x_n))$$ extended linearly to all $n$-chains. It is straightforward to check that $g_*$ is a Borel chain map.
		\item If $E$ and $F$ are Borel equivalence relations on $X$ and $Y$ respectively and $g,h:X\to Y$ are Borel homomorphisms, we say that $g$ and $h$ are \textbf{homotopic} if $$\forall x\in X,\ g(x)Fh(x)$$ and write $g\simeq h$. We can prove that $g\simeq h$ implies $g_*\simeq h_*$.
	\end{enumerate}
	
	\begin{lemma}\label{homotopy}
		If $E$ and $F$ are Borel equivalence relations on $X$ and $Y$ respectively and $g,h:X\to Y$ are Borel homomorphisms which are homotopic, then $g_*$ and $h_*$ are Borel chain homotopic.
	\end{lemma}
	
	\begin{proof}
		We implement the prism homotopy between the images of a simplex under $g$ and $h$. To do this, we define $s_n:C_n(E)\to C_{n+1}(F)$ by $$s_n(x_0,\ldots,x_n)=\sum_{j=0}^n(-1)^j\cdot(g(x_0),\ldots,g(x_j),h(x_j),\ldots,h(x_n)).$$
		We then compute
		\begin{align*}
		\partial_{n+1}s_n(x_0,\ldots,x_n)=\sum_{j=0}^n(-1)^j&\cdot\Big[\sum_{i=0}^j(-1)^i\cdot(g(x_0),\ldots,\widehat{g(x_i)},\ldots,g(x_j),h(x_j),\ldots,h(x_n))\\
		&+\sum_{i=j}^n(-1)^{i+1}\cdot(g(x_0),\ldots,g(x_j),h(x_j),\ldots,\widehat{h(x_i)},\ldots,h(x_n))\Big]
		\end{align*}
		and
		\begin{align*}
		s_{n-1}\partial_n(x_0,\ldots,x_n)=\sum_{i=0}^n(-1)^i&\cdot\Big[\sum_{j=0}^{i-1}(-1)^j\cdot(g(x_0),\ldots,g(x_j),h(x_j),\ldots,\widehat{h(x_i)},\ldots,h(x_n))\\
		&+\sum_{j=i+1}^n(-1)^{j-1}\cdot(g(x_0),\ldots,\widehat{g(x_i)},\ldots,g(x_j),h(x_j),\ldots,h(x_n))\Big].
		\end{align*}
		When we add these, all terms with $i\neq j$ cancel to give
		\begin{align*}
		(\partial_{n+1}s_n+s_{n-1}\partial_n)(x_0,\ldots,x_n)&=\sum_{i=0}^n(g(x_0),\ldots,g(x_{i-1}),h(x_i),\ldots,h(x_n))\\
		&\quad-\sum_{i=0}^n(g(x_0),\ldots,g(x_i),h(x_{i+1}),\ldots,h(x_n))\\
		&=(h(x_0),\ldots,h(x_n))-(g(x_0),\ldots,g(x_n))\\
		&=(h_*-g_*)(x_0,\ldots,x_n).
		\end{align*}
		This verifies $h_{*,n}-g_{*,n}=\partial_{n+1}s_n+s_{n-1}\partial_n$ and so $g_*\simeq h_*$.
	\end{proof}
	
	\subsection{Borel cochains}
	
	A cochain complex is the analogous object but with the arrows reversed. And there is a natural procedure for turning a Borel chain complex into a cochain complex. Fix a Borel abelian group $(A,+)$ for the remainder of this subsection. We will apply the contravariant functor $\text{Hom}_\text{Borel}(\--,A)$ from the category of Borel abelian groups to the category of abelian groups.
	
	If $C_\bullet$ is a Borel chain complex, then the abelian groups $C^n=\text{Hom}_\text{Borel}(C_n,A)$ of Borel homomorphisms from $C_n$ to $A$ form a cochain complex $C^\bullet$ with coboundary maps $\delta^n:C^n\to C^{n+1}$ given by $\delta^n(c)=c\circ\partial_{n+1}$. The indices are chosen so that the index of a map always matches that of its domain.
	
	\[
	\begin{tikzcd}[row sep=3em, column sep=4.5em]
	C^0 \arrow[r, "\delta^0"]
	& C^1 \arrow[r, "\delta^1"]
	& C^2 \arrow[r, "\delta^2"]
	& C^3 \arrow[r, "\delta^3"]
	& \cdots
	\end{tikzcd}
	\]
	
	This functor sends a Borel chain map $a_\bullet:C_\bullet\to D_\bullet$ to a cochain map $a^\bullet:D^\bullet\to C^\bullet$.
	
	\[
	\begin{tikzcd}[row sep=3em, column sep=4.5em]
	C^0 \arrow[r, "\delta^0"]
	& C^1 \arrow[r, "\delta^1"]
	& C^2 \arrow[r, "\delta^2"]
	& C^3 \arrow[r, "\delta^3"]
	& \cdots \\
	D^0 \arrow[r, "\delta^0"] \arrow[u, "a^0"]
	& D^1 \arrow[r, "\delta^1"] \arrow[u, "a^1"]
	& D^2 \arrow[r, "\delta^2"] \arrow[u, "a^2"]
	& D^3 \arrow[r, "\delta^3"] \arrow[u, "a^3"]
	& \cdots
	\end{tikzcd}
	\]
	
	And if $s_\bullet$ is a Borel chain homotopy from $a_\bullet$ to $b_\bullet$ then $s^\bullet$ is a cochain homotopy from $a^\bullet$ to $b^\bullet$.
	
	\[
	\begin{tikzcd}[row sep=3em, column sep=4.5em]
	C^0 \arrow[r, "\delta^0"]
	& C^1 \arrow[r, "\delta^1"]
	& C^2 \arrow[r, "\delta^2"]
	& C^3 \arrow[r, "\delta^3"]
	& \cdots \\
	D^0 \arrow[r, "\delta^0"] \arrow[u, shift left, "a^0"] \arrow[u, shift right, "b^0"']
	& D^1 \arrow[r, "\delta^1"] \arrow[u, shift left, "a^1"] \arrow[u, shift right, "b^1"'] \arrow[ul, "s^1"]
	& D^2 \arrow[r, "\delta^2"] \arrow[u, shift left, "a^2"] \arrow[u, shift right, "b^2"'] \arrow[ul, "s^2"]
	& D^3 \arrow[r, "\delta^3"] \arrow[u, shift left, "a^3"] \arrow[u, shift right, "b^3"'] \arrow[ul, "s^3"]
	& \cdots
	\end{tikzcd}
	\]
	
	We will use the following standard definition and result from homological algebra \cite{hatcher2002algebraic}.
	
	\begin{definition}
		If $C^\bullet$ is a cochain complex then $Z^n(C)=\text{ker}(\delta^n)$ is the group of $n$-cocycles and $B^n(C)=\text{im}(\delta^{n-1})$ is the group of $n$-coboundaries. Because $\delta^n\circ\delta^{n-1}=0$ we have $B^n(C)\subseteq Z^n(C)$ and $$H^n(C)=Z^n(C)/B^n(C)$$ is the $n^\text{th}$ cohomology group.
	\end{definition}
	
	\begin{proposition}\label{mapsoncohomology}
		If $a^\bullet:D^\bullet\to C^\bullet$ is a cochain map, then $a^n$ descends to a well-defined map on cohomology groups $a^n:H^n(D)\to H^n(C)$. And if $a^\bullet,b^\bullet:D^\bullet\to C^\bullet$ are cochain homotopic then they induce the same map on cohomology.
	\end{proposition}
	
	We can now define the cohomology groups of a Borel equivalence relation with respect to a coefficient group $A$.
	
	\begin{definition}
		\label{d:cohom}
		The group of \textbf{Borel $n$-cochains} of a Borel equivalence relation $E$ (with coefficient group $A$) is $C^n(E,A)=\text{Hom}_\text{Borel}(C_n(E),A)$. Because $C_n(E)$ is a free abelian group, any Borel cochain $c\in C^n(E,A)$ is determined by its values on simplices. As discussed above, $C^\bullet(E,A)$ is a cochain complex.
		
		Let $Z^n(E,A)=\text{ker}(\delta^n)$ and $B^n(E,A)=\text{im}(\delta^{n-1})$. We call $Z^n(E,A)$ the group of \textbf{Borel $n$-cocycles} and $B^n(E,A)$ the group of \textbf{Borel $n$-coboundaries} of $E$. We define for $n\geq1$ the $n^\text{th}$ \textbf{Borel cohomology group} $$H^n(E,A)=Z^n(E,A)/B^n(E,A).$$ We define the \textbf{cohomological dimension} of $E$ by $$\dim(E,A)=\sup_n\{n:H^n(E,A)\neq0\}$$ where we define $\dim(E,A)=0$ whenever $H^n(E,A)=0$ for all $n\ge1$. Consequently, $\dim(E,A)$ takes values in $\{0,1,2,\ldots\}\cup\{\infty\}$.
	\end{definition}

	\begin{remark}
		It is also possible to define cycles $Z_n(E)$, boundaries $B_n(E)$, and the homology groups $H_n(E)=Z_n(E)/B_n(E)$ from the Borel chain complex for $E$, but the homology groups are all trivial by contractibility. The novelty in this theory stems from the requirement that the cochains are required to be Borel functions.
	\end{remark}
	
	Before proceeding, we discuss two instances of cohomology arising in the existing literature on Borel combinatorics.
	
	\begin{example}
		Let $A=\mathbb{Z}/2\mathbb{Z}$ and let $E$ be a CBER. Then $H^1(E,A)=0$ if and only if for any bipartite Borel graph $G$, for which the connected components agree with the $E$-classes, there is a proper Borel 2-coloring of $G$.
	\end{example}
	\begin{proof}
		For one direction, consider the graph distance modulo 2 and notice that this is a Borel 1-cocycle. For the other direction, if $c$ is a nontrivial element of $H^1(E,A)$, then the Borel graph $\{(x,y): c(x,y)=1\}$ is bipartite on components where there is a nonzero value. On the components where $c$ is constant zero, let us choose an arbitrary Borel bipartite graph. Then by the assumption there is a Borel 2-coloring $d$. Modifying $d$ to constant zero on components where $c$ was constant zero, we get a witness for $c$ being a 1-coboundary.
	\end{proof}
	
	The following fact appeared in \cite[Proposition 2.5]{tserunyan2025radon}.
	
	\begin{example}
		Let $\nu$ be a $\sigma$-finite measure on $X$. Let $E$ be a countable Borel equivalence relation which is $\nu$-quasi-invariant. Then the Radon-Nikodym cocycle $\rho_\nu$ (which is an element of $Z^1(E, (\mathbb{R}_{>0},\cdot))$) is a Borel 1-coboundary on a $\nu$-conull set if and only if there is a $\sigma$-finite $E$ invariant Borel measure equivalent to $\nu$.
	\end{example}
	
	If $E$ and $F$ are Borel equivalence relations on $X$ and $Y$ respectively and $g:X\to Y$ is a Borel map which is a homomorphism from $E$ to $F$, then we have seen that there is an induced Borel chain map $g_*:C_\bullet(E)\to C_\bullet(F)$ given by $g_*(x_0,\ldots,x_n)=(g(x_0),\ldots,g(x_n))$. By functoriality we also have a natural cochain map $g^*:C^*(F,A)\to C^*(E,A)$ which gives homomorphisms of the Borel cohomology groups $g^*:H^n(F,A)\to H^n(E,A)$. The chain and cochain maps are also functorial for composition of homomorphisms $(h\circ g)_*=h_*\circ g_*$ and $(h\circ g)^*=g^*\circ h^*$.
	
	\begin{lemma}\label{disjunion}
		If $E$ is a Borel equivalence relation on $X$ and $X=X_0\sqcup X_1$ is a partition of $X$ into Borel $E$-invariant pieces, then $$H^n(E,A)\cong H^n(E|_{X_0},A)\oplus H^n(E|_{X_1},A).$$
	\end{lemma}
	
	\begin{proof}
		Every Borel $n$-cocycle splits uniquely as a sum of Borel $n$-cocycles supported on $X_0$ and $X_1$, and it is a coboundary if and only if each component is.
	\end{proof}
	
	\begin{theorem}\label{t:borelreduction}
		Let $E$ and $F$ be Borel equivalence relations on $X$ and $Y$ respectively and let $r:X\to Y$ be a Borel reduction from $E$ to $F$ which further satisfies
		\begin{enumerate}
			\item The saturation $S=[r(X)]_F$ is Borel.
			\item There is a Borel function $s:S\to X$ satisfying $r(s(y))Fy$ for any $y\in S$.
		\end{enumerate}
		Then $H^n(E,A)$ is a direct summand of $H^n(F,A)$ for all $n$. Thus $\text{dim}(E,A)\leq\text{dim}(F,A)$.
		
		Furthermore, if $E$ is countable, then (1) and (2) hold for any Borel reduction $r$.
	\end{theorem}
	
	\begin{proof}
		Because $r$ is a reduction, we must have that $s$ is a homomorphism and that $s(r(x))Ex$ for any $x\in X$. The relation $r(s(y))Fy$ shows that $$r\circ s\simeq \text{id}_S.$$ And because $r$ is a reduction we have that $$s\circ r\simeq\text{id}_X$$ so $r$ and $s$ are homotopically inverse. Therefore $$s^*\circ r^*\simeq 1_{C^\bullet(F|_S)}\quad\text{and}\quad r^*\circ s^*\simeq 1_{C^\bullet(E)}.$$ Hence $r^*:H^n(F|_S,A)\to H^n(E,A)$ and $s^*:H^n(E,A)\to H^n(F|_S,A)$ are isomorphisms showing $H^n(E,A)\cong H^n(F|_S,A)$. It follows from the previous lemma that $H^n(E,A)$ is a direct summand of $H^n(F,A)$.
		
		If $E$ is countable then the relation $R=\{(x,y):y F r(x)\}$ has countable sections $R^y$ for every $y$. The Lusin-Novikov uniformization theorem tells us that its projection $S$ is Borel and that there is a Borel section $s:S\to X$ satisfying $r(s(y))Fy$ for all $y\in S$.
	\end{proof}
	
	\begin{proposition}\label{p.trivial_cohomology_selective}
		If $E$ is selective then for any $n\geq1$ we have $H^{n}(E,A)=0$. In particular, $\dim(E,A)=0$.
	\end{proposition}
	
	\begin{proof}
		We have to show that for all $n$ we have $Z^{n}(E,A)=B^{n}(E,A)$. For this, fix a Borel $n$-cocycle $c$. Let $T\subseteq X$ be the Borel transversal that witnesses that $E$ is selective. Let us define the Borel $(n-1)$-cochain $b$ as follows:
		$$b(x_0,x_1,\ldots, x_{n-1})=c(t,x_0,\ldots,x_{n-1}),$$ where $t\in [x_0]_E\cap T$. It is easy to see that $b$ is a Borel $n$-cochain. Now we claim that $\delta b=c$. Indeed:
		\begin{align*}
		(\delta b)(x_0,\ldots,x_n)
		&=c(x_0,\ldots,x_n)+\sum_{i=0}^{n-1}(-1)^{i+1}\cdot
		c(t,x_0,\ldots,\widehat{x_i},\ldots,x_n) \\
		&=c(x_0,\ldots,x_n)-(\delta c)(t,x_0,\ldots,x_n)\\
		&=c(x_0,\ldots,x_n).
		\end{align*}
		Thus we get that $c$ is in $B^n(E,A)$, which finishes the proof.
		
	\end{proof}
	
	\begin{theorem}\label{th.induction_trivial_cohomology}
		Fix $n\geq1$ and $E=\bigcup E_k$ an increasing union of Borel equivalence relations. If $H^n(E_k,A)=H^{n+1}(E_k,A)=0$ for all $k$, then $H^{n+1}(E,A)=0$.
	\end{theorem}
	
	\begin{proof}
		Let us fix a Borel $(n+1)$-cocycle $c\in Z^{n+1}(E,A)$. Define $c_k:=c|_{E_k^{(n+1)}}$, then $c_k$ is an element of $Z^{n+1}(E_k,A)$. Therefore by the assumption $H^{n+1}(E_k,A)=0$, we can find an $n$-cochain $d_k\in C^{n}(E_k,A)$ for every $k$, such that $\delta d_k=c_k$. The idea is that we modify the $d_k$ functions so that they become compatible. We will achieve this by a recursive procedure, so let $e_0=d_0$. Assume that for some $k$ we have constructed $e_l\in C^{n}(E_l,A)$ for every $0\leq l\leq k$ with the property that $\delta e_l=c_l$ for every $0\leq l\leq k$ and that $$e_l|_{E_{l-1}^{(n)}}=e_{l-1}$$ for every $1\leq l\leq k$.
		We want to construct $e_{k+1}$ with the same properties. For this, consider the function $e_k-\left(d_{k+1}|_{E_{k}^{(n)}}\right)$. We claim that this is an element of $Z^n(E_k, A)$. Indeed, 
		$$\delta\left(e_k-\left(d_{k+1}|_{E_{k}^{(n)}}\right)\right)=\delta e_k-\left((\delta d_{k+1})|_{E_{k}^{(n)}}\right)=c_k-c_k=0.$$
		
		Thus by the assumption $H^n(E_k,A)=0$ we know that there is a Borel $n-1$-cochain $u_k\in C^{n-1}(E_k,A)$ such that $\delta u_k=e_k-\left(d_{k+1}|_{E_{k}^{(n)}}\right)$. Now we may extend $u_k$ to an $n-1$-cochain on $E_{k+1}$ in a Borel fashion by setting its value $0$ if the $n$-tuple contains two elements that are not $E_k$-equivalent. Let us set
		$$e_{k+1}:= d_{k+1}+\delta v_k.$$
		Then $e_{k+1}$ satisfies the required properties. Indeed, 
		$$e_{k+1}|_{E_k^{(n)}}:= \left(d_{k+1}|_{E_{k}^{(n)}}\right)+(\delta v_k)|_{E_k^{(n)}}=\left(d_{k+1}|_{E_{k}^{(n)}}\right)+\delta u_k=e_k.$$
		On the other hand,
		$$\delta e_{k+1}:= \delta d_{k+1}+\delta\delta v_k=c_{k+1}.$$
		Thus we can continue the recursive construction. Now set $e:=\bigcup e_k$. It is clear that $e\in C^n(E,A)$ and that $\delta e= c$. Thus $c\in B^{n+1}(E,A)$, which concludes the proof of the theorem.
	\end{proof}
	
	\begin{corollary}\label{c:hyperselectivesmalldimension}
		If $E$ is $d$-hyperselective, then for all $d<n$ we have $H^{n}(E,A)=0$. In particular, if $E$ is $d$-hyperselective then $\dim(E,A)\leq d$.
	\end{corollary}
	
	\begin{proof}
		Follows from Proposition \ref{p.trivial_cohomology_selective} and Theorem \ref{th.induction_trivial_cohomology} by induction on $d$.
	\end{proof}

	In our construction of higher-dimensional nontrivial cohomology classes, we will use the following standard construction.
	
	\begin{definition}
		If $A$ has the structure of a Borel ring, then the $\textbf{cup product}$ is a natural bilinear, associative product $\smile:C^m(E,A)\times C^n(E,A)\to C^{m+n}(E,A)$ defined by $$(p\smile q)(x_0,\ldots,x_{m+n})=p(x_0,\ldots,x_m)\cdot q(x_m,\ldots,x_{m+n}).$$
	\end{definition}
	
	\begin{lemma}\label{cupproduct}
		If $p\in Z^m(E,A)$ and $q\in Z^n(E,A)$, then $p\smile q\in Z^{m+n}(E,A)$.
	\end{lemma}
	
	\begin{proof}
		This is a standard fact, and can be found e.g. in \cite{hatcher2002algebraic}. For the sake of completeness, we repeat the proof below. Take any element $(x_0,\ldots,x_{n+m+1})$ of $E^{(n+m+1)}$. Then:
		
		\begin{align*}
		\delta(p\smile q)(x_0, \ldots,x_{n+m+1})&=\sum_{i=0}^{n+m+1}(-1)^i\cdot
		(p\smile q)(x_0,\ldots,\hat x_i,\ldots,x_{n+m+1})\\
		&=\sum_{i=0}^{n}(-1)^i\cdot
		p(x_0,\ldots,\hat x_i,\ldots,x_{n+1})\cdot
		q(x_{n+1},\ldots,x_{n+m+1})\\ 
		&\quad+\sum_{i=n+1}^{n+m+1}(-1)^i\cdot
		p(x_0,\ldots,x_n)\cdot
		q(x_n,\ldots,\hat x_i,\ldots,x_{n+m+1})\\ &=(\delta p)(x_0,\ldots,x_{n+1})\cdot q(x_{n+1},\ldots,x_{n+m+1})\\
		&\quad+(-1)^n\cdot p(x_0,\ldots,x_{n})\cdot(\delta q)(x_{n},\ldots,x_{n+m+1})=0
		\end{align*}
		
	\end{proof}
	
	\section{Commuting Borel functions}
	\label{sec:commuting}
	
	We now show how to construct nontrivial cocycles of certain equivalence relations generated by commuting Borel functions. By the results of the previous section, these cocycles witness the complexity of the equivalence relation.
	
	Let $f_1,\ldots,f_d:X\to X$ be commuting Borel functions. They induce a semigroup action $\alpha:\mathbb{N}^d\curvearrowright X$ defined by $$(a_1,\ldots a_d)\cdot x=(f_1^{a_1}\circ\cdots\circ f_d^{a_d})(x).$$ If $f_1,\ldots,f_d$ freely commute, then the orbit equivalence relation $E_\alpha$ has a canonical Borel $1$-cocycle $\Phi=(\Delta f_1,\ldots,\Delta f_d)\in Z^1(E_\alpha,\mathbb{Z}^d)$ with the property that $\Phi(x,a\cdot x)=a$ for any $a\in\mathbb{N}^d$. Note that each $\Delta f_i$ is itself a $1$-cocycle with values in $\mathbb{Z}$.
	
	We can also define the cocycle $V=\Delta f_1\smile\ldots\smile\Delta f_d\in Z^d(E_\alpha,\mathbb{Z})$ given explicitly as $$V(x_0,\ldots,x_d)=\Delta f_1(x_0,x_1)\cdot\Delta f_2(x_1,x_2)\cdot\ldots\cdot\Delta f_d(x_{d-1},x_d).$$ Note that the definition of $V$ depends only on the Borel semigroup action $\alpha$, which is determined uniquely by the tuple of freely commuting functions $(f_1,\ldots,f_d)$. As $V$ is a multilinear product of each of the independent displacement cocycles, we refer to it as the \textbf{volume cocycle}.
	
	If $f_1,\ldots,f_d$ are commuting functions then we can consider the unit cube based at $x$ as a $d$-chain in the following way. Let $S_d$ be the set of permutations of $\{1,\ldots,d\}$. For any $\sigma\in S_d$ we define the $d$-simplex $x^\sigma=(p_0,\ldots,p_d)$ by $p_0=x$ and $p_i=f_{\sigma(i)}(p_{i-1})$ for $i\geq1$. Then define the cube $d$-chain $$Q_x=\sum_{\sigma\in S_d}\text{sgn}(\sigma)\cdot x^\sigma.$$ Define $\pi_i(x_0,\ldots,x_d)=(x_0,\ldots,\hat{x}_i,\ldots,x_d)$. For each $i\in\{1,\ldots,d\}$ we can also define the $(d-1)$-chain $$Q^i_x=\sum_{\sigma(d)=i}\text{sgn}(\sigma)\cdot\pi_d(x^\sigma)$$ which represents the unit $(d-1)$-cube based at $x$ in the $d-1$ directions besides $f_i$. The following lemma says that the boundary of a cube is equal to its $2d$-many $(d-1)$-dimensional cube faces.
	
	\begin{lemma}\label{cubeboundarycomputation}
		$$\partial Q_x=(-1)^d\cdot\sum_{i=1}^dQ^i_x-Q^i_{f_i(x)}$$
	\end{lemma}
	
	\begin{proof}
		We compute $$\partial Q_x=\sum_{\sigma\in S_d}\sum_{i=0}^d(-1)^i\cdot\text{sgn}(\sigma)\cdot\pi_i(x^\sigma).$$ For $0<i<d$ we observe that $\pi_i(x^\sigma)=\pi_i(x^{\sigma\circ(i,i+1)})$ and that $\sigma$ and $\sigma\circ(i,i+1)$ have opposite signs. The corresponding terms cancel in pairs and we have $$\partial Q_x=\sum_{\sigma\in S_d}\text{sgn}(\sigma)\cdot\Big(\pi_0(x^\sigma)+(-1)^d\cdot\pi_d(x^\sigma)\Big).$$ We also observe that $\pi_0(x^\sigma)=\pi_d((f_{\sigma(1)}(x))^{\sigma\circ\tau})$ where $\tau$ is the permutation of addition by $1$ modulo $d$. Using that $\text{sgn}(\tau)=(-1)^{d+1}$ and reindexing the first term by $\sigma\mapsto\sigma\circ\tau^{-1}$ we have
		\begin{align*}
		\partial Q_x&=\sum_{\sigma\in S_d}\text{sgn}(\sigma)\cdot\Big((-1)^{d+1}\cdot\pi_d((f_{\sigma(d)}(x))^{\sigma})+(-1)^d\cdot\pi_d(x^\sigma)\Big)\\
		&=(-1)^d\cdot\sum_{i=1}^d\sum_{\sigma(d)=i}\text{sgn}(\sigma)\cdot\Big(-\pi_d((f_i(x))^\sigma)+\pi_d(x^\sigma)\Big)\\
		&=(-1)^d\cdot\sum_{i=1}^d(Q^i_x-Q^i_{f_i(x)})
		\end{align*}
		as desired.
	\end{proof}
	
	The following lemma says that the volume of a unit cube is $1$.
	
	\begin{lemma}\label{cubevolumecomputation}
		$V(Q_x)=1$
	\end{lemma}
	
	\begin{proof}
		We have
		\begin{align*}
		V(Q_x)&=\sum_{\sigma\in S_d}\text{sgn}(\sigma)\cdot V(x^\sigma)\\
		&=\sum_{\sigma\in S_d}\text{sgn}(\sigma)\cdot\Delta f_1(x,f_{\sigma(1)}(x))\cdot\Delta f_2(f_{\sigma(1)}(x),f_{\sigma(2)}f_{\sigma(1)}(x))\cdot\ldots\\
		&=1
		\end{align*}
		because the only nonzero term has $1=\sigma(1),\ 2=\sigma(2),\ldots$ etc.
	\end{proof}
	
	\begin{theorem}\label{t:nontrivialcocycle}
		If $f_1,\ldots,f_d:[\mathbb{N}]^\mathbb{N}\to[\mathbb{N}]^\mathbb{N}$ are freely commuting internal Borel functions, then $V\not\in B^d(E_\alpha,\mathbb{Z})$ for the action $\alpha$ determined by $(f_1,\ldots,f_d)$. In particular $H^d(E_\alpha,\mathbb{Z})\neq0$.
	\end{theorem}
	
	\begin{proof}
		Suppose that $V\in B^d(E_\alpha,\mathbb{Z})$, so $V=\delta c$ for some $c\in C^{d-1}(E_\alpha,\mathbb{Z})$. Fix an integer $m\geq 2$. By the Galvin-Prikry theorem, there is a Ramsey cube $[x]^\mathbb{N}$ such that each of the functions $\{z\mapsto c(Q^i_z)\text{ mod }m\}$ is constant on $[x]^\mathbb{N}$ for $1\leq i\leq d$.
		
		For any $i$ we have that $c(Q^i_x)\equiv c(Q^i_{f_i(x)})\text{ mod }m$ because $f_i(x)\in[x]^\mathbb{N}$. Thus
		\begin{align*}
		1&=V(Q_x)\\
		&=(\delta c)(Q_x)\\
		&=c(\partial Q_x)\\
		&=(-1)^d\sum_{i=1}^dc(Q^i_x)-c(Q^i_{f_i(x)})\\
		&\equiv0\text{ mod }m,
		\end{align*}
		a contradiction. Thus $V\not\in B^d(E_\alpha,\mathbb{Z})$.
		
	\end{proof}
	
	\begin{remark}
		The above proof shows that the reduction of $V$ modulo $m$ is a nontrivial cocycle in $H^d(E,\mathbb{Z}/m\mathbb{Z})$ for any $m\geq2$.
	\end{remark}
	
	\begin{corollary}\label{c.dim_commuting_internal_lower bound}
		If $f_1,\ldots,f_d:[\mathbb{N}]^\mathbb{N}\to[\mathbb{N}]^\mathbb{N}$ are freely commuting internal Borel functions, then $\dim(E_\alpha,\mathbb{Z})\geq d$.
	\end{corollary}
	
	\begin{corollary}\label{c.hyper_commuting_internal_lower bound}
		If $f_1,\ldots,f_d:[\mathbb{N}]^\mathbb{N}\to[\mathbb{N}]^\mathbb{N}$ are freely commuting internal Borel functions, then $E_\alpha$ is not $(d-1)$-hypersmooth.
	\end{corollary}
	
	\begin{proof}
		It follows from $\dim(E_\alpha,\mathbb{Z})\geq d$ that $E_\alpha$ is not $(d-1)$-hyperselective. Applying this to any Ramsey cube shows that $E_\alpha$ is not $(d-1)$-hyperselective on any Ramsey cube, so $E_\alpha$ is not $(d-1)$-hypersmooth by Theorem \ref{t:smoothtoselective}.
	\end{proof}
	
	\section{Computing cohomology}
	\label{sec:compcoh}
	
	In this section we present techniques for computing the cohomological dimension of Borel equivalence relations given a Borel assignment of contractible structures to its classes. In this setting whether a top cochain is a coboundary reduces to the question of whether a certain local labeling problem (with inputs) can be solved on the contractible structures in a Borel way. This method covers the case described in the previous section but also constructs CBERs of higher cohomological dimension.
	
	If $f_1,\ldots,f_d:X\to X$ are freely commuting Borel functions generating the Borel equivalence relation $E$, then the classes of $E$ naturally have the structure of contractible $d$-dimensional complexes. For $n\leq d$ let $C_n(K)$ be the subgroup generated by the unit $n$-dimensional cubes in $C_n(E)$ based at each $x\in X$ in every direction. And for $n>d$ let $C_n(K)=0$. Because the boundary of a cube is an additive combination of cubes, the boundary maps restrict to $\partial:C_n(K)\to C_{n-1}(K)$ to give another Borel chain complex $C_\bullet(K)$. We call $C_\bullet(K)$ the \textbf{cube complex} for $(f_1,\ldots,f_d)$.
	
	Exactly as the cohomology of a space can be computed from a triangulation, the Borel cohomology of the equivalence relation $E$ generated by freely commuting $f_1,\ldots f_d$ can be computed from the cube complex. This is how we will show that $\dim(E,A)\leq d$ and find a characterization of the top cohomology group $H^d(E,A)$.
	
	Because the $f_i$ freely commute, the cube complex they generate is contractible in each component, and the homology groups vanish. Precisely, let $Z_n(K)$ be the kernel of $\partial:C_n(K)\to C_{n-1}(K)$ and let $B_n(K)$ be the image of $\partial:C_{n+1}(K)\to C_n(K)$. Then for all $n\geq1$, $Z_n(K)=B_n(K)$ and for $n\geq0$ there is a \textbf{filling function} $F^K:B_n(K)\to C_{n+1}(K)$ satisfying $\partial(F(q))=q$. Note that $F^K$ is \textit{not required to be a homomorphism}.
	
	\begin{lemma}\label{cubefilling}
		The filling function for the cube complex $F^K$ can be chosen to be Borel.
	\end{lemma}
	
	\begin{proof}
		Fix a Borel linear order $<$ on $X$. For $q\in Z_n(K)$ let $\text{supp}(q)=(v_1,\ldots,v_k)\in X^{<\mathbb{N}}$ be the $<$-increasing enumeration of all vertices of cubes in $q$. Note that $\supp$ is a Borel function.
		
		For $x\in X$, let $O(x)$ denote its forward orbit under the $f_i$. By contractibility we know that there exists $r\in C_{n+1}(K)$ such that $\partial(r)=q$. Furthermore $r$ can be taken such that $\supp(r)\in(O(v_1)\cup\ldots\cup
		O(v_k))^{<\mathbb{N}}$. Therefore there are $r_1,\ldots r_k\in C_{n+1}(K)$ such that $r=r_1+\ldots+r_k$ and each $r_i$ is supported in $O(v_i)$. Each $r_i$ is specified by a finite object in the countable set $O(v_i)$, so we can define $F^K(q)=r$ where $r=r_1+\ldots+r_k$ and $(r_1,\ldots,r_k)$ is chosen minimally to satisfy $\partial r=q$.
	\end{proof}
	
	\begin{remark}
		If $E$ is a countable Borel equivalence relation, with the structure of a contractible complex on each class, then such a filling function can always be taken to be Borel by an application of the Lusin-Novikov uniformization theorem. The above proof shows that this can also be achieved in the case of the cube complex associated to freely commuting Borel functions even if they are not countable-to-one.
	\end{remark}
	
	Even without the condition that $E$ is countable we can still define a Borel filling function for the full Borel chain complex of $E$.
	
	\begin{lemma}\label{simplexfilling}
		For any Borel equivalence relation $E$ on $X$, there is a Borel filling function $F^E:B_n(E)\to C_{n+1}(E)$ satisfying $\partial(F(q))=q$.
	\end{lemma}
	
	\begin{proof}
		For $x\in X$ and $(x_0,\ldots,x_n)$, define $x*(x_0,\ldots,x_n)=(x,x_0,\ldots,x_n)$ and extend this linearly to define $x*q$ for any $q\in C_n(E)$. This satisfies $\partial(x*q)=q-x*\partial q$. Let $g:B_n(E)\to X$ be the Borel function which picks the least element of the support under a fixed Borel linear order of $X$. We define $F^E(q)=g(q)*q$ for chains $q$ which are supported in a single $E$-class and extend $F^E$ additively to all chains. We then check $$\partial(F^E(q))=\partial(g(q)*q)=q-g(q)*\partial(q)=q$$ for any $q\in B_n(E)$.
	\end{proof}
	
	The filling functions are useful for showing that two Borel chain complexes compute the same Borel cohomology. For this we need the following definition.
	
	\begin{definition}
		We call a Borel chain complex $C_\bullet$ a \textbf{resolution} if
		\begin{itemize}
			\item The homology groups are trivial: $Z_n=B_n$ for all $n\geq1$
			\item Each $C_n$ is a free abelian group on a Borel set of basis elements.
			\item There is a Borel filling function $F:B_n\to C_{n+1}$ for $n\geq0$ satisfying $\partial(F(q))=q$.
		\end{itemize}
	\end{definition}
	
	\begin{lemma}\label{le.resolutions_equivalent}
		Let $C_\bullet$ and $D_\bullet$ be Borel chain complexes such that
		\begin{itemize}
			\item $C_\bullet$ and $D_\bullet$ are resolutions
			\item There is a Borel isomorphism from $C_0$ to $D_0$ sending $\text{im}(\partial_1^C)$ to $\text{im}(\partial_1^D)$.
		\end{itemize}
		There are Borel chain maps $a_\bullet:C_\bullet\to D_\bullet$ and $b_\bullet:D_\bullet\to C_\bullet$ such that $b_\bullet\circ a_\bullet\simeq1_{C_\bullet}$ and $a_\bullet\circ b_\bullet\simeq1_{D_\bullet}$.
	\end{lemma}
	
	\begin{proof}
		Fix Borel filling functions $F^C$ and $F^D$ for $C_\bullet$ and $D_\bullet$ respectively. Let $a_0:C_0\to D_0$ be a Borel isomorphism preserving $\text{im}(\partial_1)$ and let $b_0:D_0\to C_0$ be its inverse.
		
		For $n\geq1$ we recursively define $a_n(q)=F^D(a_{n-1}\partial (q))$ for each generator $q$ and extend the definition linearly to all $q$. If it is well-defined, then we automatically have $\partial a_n(q)=a_{n-1}\partial (q)$. It is well-defined for $n=1$ by our assumption on $a_0$. And it is well-defined for $n\geq2$ because $\partial a_{n-1}\partial (q)=a_{n-2}\partial\partial(q)=0$ by the previous case.
		
		Analogously we define $b_n(q)=F^C(b_{n-1}\partial (q))$ for each generator $q$ and extend the definition linearly to all $q$. Just as before we automatically have $\partial b_n(q)=b_{n-1}\partial (q)$ if it is well-defined. And again it is well-defined because $\partial b_{n-1}\partial (q)=b_{n-2}\partial\partial(q)=0$ by the previous case.
		
		Next we construct a Borel chain homotopy $s_\bullet$ from $b_\bullet\circ a_\bullet$ to $1_{C_\bullet}$. We define $s_n(q)=F^C(q-b_na_n(q)-s_{n-1}\partial(q))$ on generators $q$ and extend linearly so that we will have $\partial s_n(q)=q-b_na_n(q)-s_{n-1}\partial(q)$ as desired. It remains to check for well-definedness
		\begin{align*}
		\partial(q-b_na_n(q)-s_{n-1}\partial(q))&=\partial q-\partial b_na_n(q)-\partial s_{n-1}\partial(q)\\
		&=\partial q-b_{n-1}a_{n-1}\partial(q)-\partial s_{n-1}\partial(q)\\
		&=(1-b_{n-1}a_{n-1}-\partial s_{n-1})\partial(q)\\
		&=s_{n-2}\partial\partial q\\
		&=0
		\end{align*}
		by the inductive hypothesis.
		
		And finally we construct a Borel chain homotopy $t_\bullet$ from $a_\bullet\circ b_\bullet$ to $1_{D_\bullet}$. We define $t_n(q)=F^D(q-a_nb_n(q)-t_{n-1}\partial(q))$ on generators $q$ and extend linearly so that we will have $\partial t_n(q)=q-a_nb_n(q)-t_{n-1}\partial(q)$ as desired. We check \begin{align*}
		\partial(q-a_nb_n(q)-t_{n-1}\partial(q))&=\partial q-\partial a_nb_n(q)-\partial t_{n-1}\partial(q)\\
		&=\partial q-a_{n-1}b_{n-1}\partial(q)-\partial t_{n-1}\partial(q)\\
		&=(1-a_{n-1}b_{n-1}-\partial t_{n-1})\partial(q)\\
		&=t_{n-2}\partial\partial q\\
		&=0
		\end{align*}
		by the inductive hypothesis.
	\end{proof}
	
	\begin{remark}\label{degchainrem}
		Another natural simplicial structure on an equivalence relation $E$ comes from the non-degenerate chains: those $(x_0,\ldots,x_n)$ satisfying $x_i\neq x_{i+1}$ for all $i$. The boundary map is then redefined to sum over those $(x_0,\ldots,\hat{x}_i,\ldots,x_n)$ which are nondegenerate. In fact, Hart uses these chains to define the Borel cohomology groups of a CBER \cite{Hart12} (so Borel cocycles must vanish on degenerate chains). By the above lemma, the cohomology groups obtained from these two conventions are isomorphic for any CBER.
	\end{remark}
	
	We can also apply the comparison result to the case of freely commuting Borel functions.
	
	\begin{theorem}\label{t:cubescomputesame}
		Let $f_1,\ldots,f_d:X\to X$ be freely commuting Borel functions generating the equivalence relation $E$. The Borel chain complexes $C_\bullet(E)$ and $C_\bullet(K)$ are chain homotopy equivalent therefore the cohomology groups are isomorphic $$H^n(E,A)\cong H^n(K,A)$$ for every $n$.
	\end{theorem}
	
	\begin{proof}
		By definition, $C_0(E)$ and $C_0(K)$ are each the free abelian group on the underlying space $X$. Also, $\text{im}(\partial_1^E)$ is the subgroup generated by $0$-chains of the form $x-y$ with $xEy$. Because the cube complex spans the same equivalence relation, $\text{im}(\partial_1^K)$ is the same subgroup. Therefore, the preceding lemma gives us chain maps $a_\bullet:C_\bullet(E)\to C_\bullet(K)$ and $b_\bullet:C_\bullet(K)\to C_\bullet(E)$ such that $b_\bullet\circ a_\bullet\simeq1_{C_\bullet(E)}$ and $a_\bullet\circ b_\bullet\simeq1_{C_\bullet(K)}$.
		
		Applying the functor $\text{Hom}_\text{Borel}(\--,A)$ yields the cochain homotopy equivalence $a^\bullet\circ b^\bullet\simeq1_{C^\bullet(E,A)}$ and $b^\bullet\circ a^\bullet\simeq1_{C^\bullet(K,A)}$. These give isomorphisms of the cohomology groups $$H^n(E,A)\cong H^n(K,A)$$ as desired.
	\end{proof}
	
	\begin{corollary}\label{c.dim_commuting functions_upper bound}
		If $f_1,\ldots,f_d:X\to X$ are freely commuting Borel functions generating $E$, then $\text{dim}(E,A)\leq d$.
	\end{corollary}
	
	\begin{proof}
		By definition $C_n(K)=0$ for $n>d$. Therefore $C^n(K,A)=0$ and so $$H^n(E,A)\cong H^n(K,A)=Z^n(K,A)/B^n(K,A)=0$$ by the previous theorem.
	\end{proof}
	
	\begin{corollary}\label{topcohomology}
		If $f_1\ldots,f_d:X\to X$ are freely commuting Borel functions generating $E$, then $H^d(E,A)$ is isomorphic to the quotient of the group $\text{Borel}(X,A)$ of all Borel functions from $X$ to $A$ by the subgroup generated by functions of the form $c-c\circ f_i$ for $c\in\text{Borel}(X,A)$.
	\end{corollary}
	
	\begin{proof}
		By definition $C_{d+1}(K)=0$ and so $C^{d+1}(K,A)=0$. Thus $Z^d(K,A)=C^d(K,A)$. A function $c\in C^d(K,A)$ is a Borel function on cubes, which can be identified with a Borel function on $X$ by identifying the cube $Q_x$ with $x$. Under this identification, the cube boundary formula shows that $B^d(K,A)$ is generated by functions of the form $c-c\circ f_i$ for $c\in\text{Borel}(X,A)$.
	\end{proof}
	
	The above computation of $H^d(E,A)$ gives an alternative proof of $H^d(E,\mathbb{Z})\neq0$ when $E$ is generated by  commuting internal functions $f_1,\ldots f_d$ on $[\mathbb{N}]^\mathbb{N}$. If $A=\mathbb{Z}$ then the constant $1$ function is not a sum of functions of the form $c-c\circ f_i$. Such functions are $0$ modulo $m$ (for a fixed $m$) on a Ramsey cube by the Galvin-Prikry theorem. When $m=2$ this recovers the uneven colorings of Theorem \ref{t:toy}.
	
	\begin{theorem}\label{treeableimpliesdimensionone}
		If $E$ is a treeable Borel equivalence relation on $X$, then $\text{dim}(E,A)\leq 1$.
	\end{theorem}
	
	\begin{proof}
		Let $T\subset X^2$ be a (directed) treeing of $E$, so the components of $T$ are exactly the $E$-classes and $T$ is irreflexive, antisymmetric, and acyclic.
		
		We define a Borel chain complex $C_\bullet(T)$ where $C_0(T)=C_0(E)$, $C_1(T)\subseteq C_1(E)$ is the free abelian group on $T$, and $C_n(T)=0$ for all $n\geq2$. Then $C_\bullet(T)$ is a Borel chain complex with the inherited boundary map $\partial$.
		
		To show $C_\bullet(T)$ is a resolution we need to construct a filling function $F:\text{im}(\partial_1)\to C_1(T)$. First we observe $\text{im}(\partial_1^T)=\text{im}(\partial_1^E)$ is the subgroup of $0$-chains which sum to zero on each $E$-class. Using a Borel linear order of $X$, such chains can be written in the form $q=\sum_ix_i-y_i$ for $x_iEy_i$ in a Borel way. And because $T$ is a treeing, there is a unique path from $x_i$ to $y_i$. This uniqueness lets us select such a path $p_i$ in a Borel way. Define the filling function by $F(q)=\sum_i p_i$.
		
		We conclude that $H^n(E,A)\cong H^n(T,A)$ for all $n$. Because $C_n(T)=0$ for $n\geq 2$ we have $\text{dim}(E,A)\leq1$.
	\end{proof}
	
	A free actions of a product of free groups can also be given a natural contractible cube structure $P$. We can use this to compute the dimension of the corresponding CBERs.
	
	\begin{theorem}\label{dimensionupperboundproductoffree}
		If $E$ is the orbit equivalence relation of a free Borel action of the product of $d$ copies of the rank $2$ free group $\Gamma=\mathbb{F}_2\times\ldots\times\mathbb{F}_2$, then $\text{dim}(E,A)\leq d$.
	\end{theorem}
	
	\begin{proof}
		Let $\Gamma\curvearrowright X$ be a free Borel  action generating $E$. Let $x\in X$, let $I\subseteq\{1,\ldots,d\}$ be a subset of size $n$, and let $w$ be a word in the $2$ generators of $\mathbb{F}_2$ of length $n$. Then there is an $n$-dimensional cube $Q_x^{I,w}$ from $x$ in the coordinate directions of $I$ along the generators supplied by $w$.
		
		There is a Borel chain complex $C_\bullet(P)$ where $C_n(P)$ is generated by these $n$-dimensional cubes for $n\leq d$ and $C_n(P)=0$ for $n>d$. Because the action is free and $C_\bullet(P)$ gives each orbit the structure of a product of trees, we have $Z_n(P)=B_n(P)$ for all $n\geq1$. And because $E$ is countable, the Lusin-Novikov theorem tells us that $C_\bullet(P)$ has a Borel filling function. As before $\text{im}(\partial_1^P)=\text{im}(\partial_1^E)$ because the complex spans the $E$-classes.
		
		Therefore as before $C_\bullet(P)$ and $C_\bullet(E)$ have the same Borel cohomology. Thus $H^n(E,A)=0$ for any $n>d$.
	\end{proof}
	
	As in the computation with freely commuting functions, the top Borel cohomology group $H^d(E,A)$ can be computed from the contractible complex provided by its natural cube structure. If $E$ is generated by a free probability-measure-preserving action of $\Gamma$ then there is a natural invariant probability measure on the $d$-dimensional cubes of the action. In this case we say $c\in C^d(P,A)=Z^d(P,A)$ is an \textbf{$\varepsilon$-approximate coboundary} if there is $b\in C^{d-1}(P,A)$ such that $c$ and $\delta b$ disagree on a set of measure less than $\varepsilon$.
	
	The following construction mirrors closely the work of Gaboriau and Seward on $\ell^2$ cohomological invariants \cite{GaboriauSeward2019} computed through sofic approximations. We remark that these are the only cocycles which we construct through measure-theoretic rather than Ramsey-theoretic methods.
	
	\begin{theorem}\label{dimensionlowerboundproductoffree}
		Let $P_d$ be the set of $d$-dimensional cubes of $\Gamma=\mathbb{F}_2\times\ldots\times\mathbb{F}_2$. Let $E$ be the orbit equivalence of the free part of the shift action of $\Gamma$ on $\{0,1\}^{P_d}$. There exists $c\in Z^d(P,\mathbb{Z}/2\mathbb{Z})$ and $\varepsilon>0$ (only depending on $d$) such that $c$ is not an $\varepsilon$-approximate coboundary for the product measure. In particular $H^d(E,\mathbb{Z}/2\mathbb{Z})\neq0$ so $\dim(E,\mathbb{Z}/2\mathbb{Z})=d$.
	\end{theorem}
	
	\begin{proof}
		Define $c\in Z^d(P,\mathbb{Z}/2\mathbb{Z})$ by $c(Q^{I,w}_x)=x(Q^{I,w}_1)$. We fix $\eta<\frac{1}{2}$ small enough that $H(\eta)<2^{-d}$ and let $\varepsilon=\frac{1}{4}\eta$ where $$H(p)=-p\log(p)-(1-p)\log(1-p)$$ is the binary entropy function.
		
		Suppose that $c$ is a $\varepsilon$-approximate coboundary, so there is $b\in C^{d-1}(P,A)$ such that $c$ and $\delta b$ disagree on $<\varepsilon$ measure of the $d$-dimensional cubes. Because $b$ is a measurable function we can approximate $b$ arbitrarily well in measure with a finitary function $b'$. Precisely, there is a finite window $W\subseteq P_d$ and a $(d-1)$-cochain $b'\in C^{d-1}$ such that for any $I$ and $w$ the value $b'(Q^{I,w}(x))$ depends only on $x|_W$ and so that still $\delta b'$ and $c$ disagree on $<2\varepsilon$ measure of cubes.
		
		Since $b'$ is finitary, if $\mathbb{F}_2\curvearrowright S$ is an action on a finite set such that the graph ($1$-complex) $S$ has large enough girth, then $b'$ can be applied to any $\{0,1\}$-labelling of the $d$-dimensional cubes of $S\times\ldots\times S$. Markov's inequality tells us that for $|S|$ large, the probability that a uniform random $c\in C^d(S\times\ldots\times S,\mathbb{Z}/2\mathbb{Z})$ is a $4\varepsilon$-approximate coboundary is $\geq\frac{1}{2}$.
		
		We now compute the cohomology of $S\times\ldots\times S$ as an ordinary finite complex. We have that the number of edges of $S$ is $2|S|$, the number of vertices of $S\times\ldots\times S$ is $|S|^d$, and the number of $d$-dimensional cubes of $S\times\ldots\times S$ is $2^d|S|^d$. Therefore $\text{dim}\ H^1(S,\mathbb{Z}/2\mathbb{Z})=|S|+1$ and the K\"unneth formula tells us that $\text{dim}\ H^d(S\times\ldots\times S,\mathbb{Z}/2\mathbb{Z})=(|S|+1)^d\geq|S|^d$. Thus $\text{dim}\ B^d(S\times\ldots\times S,\mathbb{Z}/2\mathbb{Z})\leq2^d|S|^d-|S|^d$. We use the Hamming bound for the size of a ball in a vector space over $\mathbb{Z}/2\mathbb{Z}$ $$\Big|\big\{V\subseteq\{1,\ldots,k\}:|V|\leq\eta k\big\}\Big|\leq 2^{kH(\eta)}$$ to conclude $$\Big|\big\{c\in C^d(S\times\ldots\times S,\mathbb{Z}/2\mathbb{Z}):\text{$c$ is an $\eta$-appr. cob.}\big\}\Big|\leq 2^{2^d|S|^d-|S|^d}\cdot2^{2^d|S|^dH(\eta)}.$$ So if $c\in C^d(S\times\ldots\times S,\mathbb{Z}/2\mathbb{Z})$ is uniform random, then $$\mathbb{P}[\text{$c$ is an $\eta$-appr. cob.}]\leq2^{|S|^d(2^dH(\eta)-1)}\to 0$$ as $|S|$ increases because $H(\eta)<2^{-d}$. This contradicts the earlier conclusion that a random cocycle is an $\eta$-approximate coboundary with probability bounded below by $\frac{1}{2}$.
	\end{proof}
	
	\begin{remark}
		The $\{0,1\}$-valued cochain used in the above proof can also be regarded as taking values in $\{0,1\}\subseteq\mathbb{Z}$ for the coefficient group $A=\mathbb{Z}$. Then the proof shows that $c\in H^d(E,\mathbb{Z})$ is nontrivial and remains nontrivial when reduced to $H^d(E,\mathbb{Z}/2\mathbb{Z})$.
	\end{remark}
	
	\section{Separating Equivalence Relations by Dimension}
	
	\label{sec:separating}
	
	We saw that a countable Borel equivalence relation cannot reduce to a Borel equivalence relation of strictly smaller dimension. Our examples of Borel equivalence relations generated by freely commuting internal Borel functions exhibit the same dimension rigidity under Borel reduction. To prove this we need the following lemma.
	
	\begin{lemma}\label{passreductiontocube}
		Let $E$ be a Borel equivalence relation on $X=[\mathbb{N}]^\mathbb{N}$, and let $F$ be a Borel equivalence relation on $Y$ such that there exists a countable family of Borel functions $f_i:Y\to Y$ with $$y Fy'\iff\exists i,\ \exists j,\ f_i(y)=f_j(y').$$ If $r:X\to Y$ reduces $E$ to $F$, then there is a Ramsey cube $C$ such that
		\begin{enumerate}
			\item The saturation $S=[r(C)]_F$ is Borel.
			\item There is a Borel function $s:S\to X$ satisfying $r(s(y))Fy$ for any $y\in S$.
		\end{enumerate}
	\end{lemma}
	
	\begin{proof}
		Embed $Y$ in $2^\mathbb{N}$ and apply Lemma \ref{canonization lemma} to the collection of functions $h_i=f_i\circ r$ to find a cube $C$ such that $(f_i\circ r)(C)$ is Borel and $(f_i\circ r)|_C$ has a Borel right inverse for all $i$.
		
		Let $W=\bigcup_i(f_i\circ r)(C)$ and note that $S=[r(C)]_F=\bigcup_jf_j^{-1}(W)$ is Borel. Now we define $s:S\to C$. For $y\in S$, let $j$ be least such that $f_j(y)\in W$. Then let $i$ be least such that $f_j(y)\in(f_i\circ r)(C)$. Using a Borel right inverse for $(f_i\circ r)$ we can select $x\in X$ such that $(f_i\circ r)(x)=f_j(y)$. Letting $x=s(y)$ defines the desired Borel function $s$.
	\end{proof}
	
	\begin{theorem}\label{th.non-reducibility}
		Let $E$ be generated by $d$ freely commuting internal Borel functions on $[\mathbb{N}]^\mathbb{N}$. Then $E$ is not Borel reducible to any Borel equivalence relation $F$ generated by $<d$ freely commuting Borel functions on $Y$.
	\end{theorem}
	
	\begin{proof}
		Suppose there is a Borel reduction $r:X\to Y$ from $E$ to $F$. By the previous lemma, there is a Ramsey cube $C$ such that $r|_C$ satisfies the conditions (1) and (2) and so $\text{dim}(E|_C,\mathbb{Z})\leq\text{dim}(F,\mathbb{Z})$. In the application of the lemma, the collection of $f_i$ is the set of finite compositions of the commuting Borel functions generating $F$. 
		
		Because the functions generating $E$ are internal and $C$ is a Ramsey cube, the equivalence relation $E|_C$ is also generated by $d$ many freely commuting internal Borel functions. Therefore $\text{dim}(E|_C,\mathbb{Z})=d$. But because $F$ is generated by $<d$ many freely commuting Borel functions, we have $\text{dim}(E,\mathbb{Z})<d$, a contradiction.
	\end{proof}
	
	\section{Examples}
	\label{sec:examples}
	
	The aim of this section is to provide examples for families of freely commuting internal functions on $[\mathbb{N}]^{\mathbb{N}}$. In Examples \ref{ex.shiftA} and \ref{ex.shiftA_f} we construct a pair of functions, while in Example \ref{ex.primes} and \ref{ex.tables} a countably infinite family of freely commuting internal functions is given. Corollaries \ref{c.dim_commuting_internal_lower bound}, \ref{c.hyper_commuting_internal_lower bound} and \ref{c.dim_commuting functions_upper bound} can be applied in every case, thus we get examples for every $d\in\mathbb{N}$ of equivalence relations which are not $d-1$ hypersmooth, but for which $\dim(E,\mathbb{Z})=d$. Thus, this section concludes the proof of Theorem \ref{t:mainintro}. By Theorem \ref{th.non-reducibility} we also get that the examples for different dimensions $d$ are indeed different with respect to Borel bireducibility.
	
	Recall the example from Section \ref{sec:toy}.
	\begin{example}
		Let $A:\omm\rightarrow\omm$ denote the following function:
		\begin{equation*}
		A(x)_n=x_{x_n+n}.
		\end{equation*}
	\end{example}
	
	We claim that the function $A$ and the shift function $S$ freely commute.
	
	\begin{proposition} 
		\label{pr:free}
		The functions $A$ and $S$ freely commute.
	\end{proposition}
	\begin{proof}
		First, we check by an easy calculation that the two functions above indeed commute:
		\begin{align*}
		A(S(x))_n=S(x)_{S(x)_n+n}=S(x)_{x_{n+1}+n}=x_{x_{n+1}+n+1}=A(x)_{n+1}=S(A(x))_n.
		\end{align*}
		Now we show that they freely commute. So take $k,l,m,n\in\om$ such that $A^kS^n(x)=A^lS^m(x).$ Clearly, we may assume that $k\leq l$ and $m\leq n$. Let $y=A^kS^m$, then we get that $A^{l-k}(x)=S^{n-m}(x)$. But notice, that if $l-k>0$, then $|x\setminus A^{l-k}(x)|=\infty$, whereas this cannot hold for $|x\setminus S^{n-m}(x)|<\infty$. Thus $l=k$, and therefore $n=m$ too.
	\end{proof}   
	
	\begin{example}\label{ex.shiftA_f}
		Calculations similar to those above show that the shift function freely commutes with the function $A_f$, given by the formula $A_f(x)_n=x_{f(S^n(x))+n}$, where $f$ is any Borel function $[\mathbb{N}]^\mathbb{N}\rightarrow \mathbb{N}$ with the property that $f(x)\leq f(S(x))$, and $f(S^n(x))< f(S^{n+1}(x))$ holds infinitely many times. One can actually show that every internal function that freely commutes with the shift is of this form. 
	\end{example}
	
	Next, we will provide two countably infinite families of freely commuting internal functions on $[\mathbb{N}]^\mathbb{N}$.

	\begin{example}\label{ex.primes}
		Let $p_d$ denote the $d^{th}$ prime number. Define $(f_d(x))_n:=x_{n\cdot {p_d}}$.
	\end{example}
	
	It is clear that the functions $f_d$ commute pairwise. Indeed, $f_d(f_d'(x))_n=f_d'(x)_{n\cdot {p_d}}=x_{n\cdot {p_d}\cdot {p_d'}}=f_d'(f_d(x))$. The fact that the countable family $\{f_d:d\in\mathbb{N}\}$ commutes freely follows from the fundamental theorem of arithmetic.

	The next example is somewhat technical to describe, but is more canonical in some sense. For this example, we introduce the following space.
	
	\begin{definition}
		Let $\mathcal{T}_d$ denote the set of $d$-dimensional tables that are filled with natural numbers. That is, $\mathcal{T}_d={\mathbb{N}}^{\left(\mathbb{N}^d \right)}$. Moreover, let $\mathcal{T}_\infty$ denote ${\mathbb{N}}^{\left(\mathbb{N}^{\bigoplus\mathbb{N}} \right)}$. Let $D_n^d$ (where $n\leq d$) denote the function on $\mathcal{T}_d$ that deletes the first $(d-1)$-dimensional slice perpendicular to the $n$th coordinate axis. That is, $D_n^d(x)(v)=x(v+e_n)$ for every $v\in\mathbb{N}^d$. This makes sense in the case $d=\infty$ as well.
	\end{definition}
	
	It is easy to see that for fixed $d\in \mathbb{N}\cup \infty$ the family $\{D_n^d: n\leq d\}$ commutes. Indeed, $D_m^d(D_n^d(x))(v)=D_n^d(x)(v+e_m)=x(v+e_n+e_m)=D_n^d(D_m^d(x))(v)$. One could restrict the functions to the subset of $\mathcal{T}_d$ where the tables are filled injectively, which we will denote by $\mathcal{T}_d^{inj}$. Notice that $\mathcal{T}_d^{inj}$ is forward invariant, thus the restriction of $D_n^d$ is defined at every point. Also, notice that the family $\{D_n^d: n\leq d\}$ freely commutes when restricted to $\mathcal{T}_d^{inj}$. 
	
	Let us fix $d\in\mathbb{N}\cup \infty$. The idea is that we will construct an embedding of $[\mathbb{N}]^\mathbb{N}$ into $\mathcal{T}_d^{inj}$ with the property that the image will be forward invariant with respect to the functions $\{D_n^d: n\leq d\}$. By the injectivity and the forward invariance we can pull back the family $\{D_n^d: n\leq d\}$ to the Ramsey space. When $d=\infty$, $\mathbb{N}^d$ should be read as ${\mathbb{N}}^{\left(\mathbb{N}^{\bigoplus\mathbb{N}} \right)}$.
	
	To construct the map, let us fix a sequence of positive real numbers $r_1,r_2\ldots$, which are independent over $\mathbb{Q}$ and have the additional property that $r_i>i$. This gives an order $\prec$ on $\mathbb{N}^d$, namely let $v\prec w$ if $\sum_{n\leq d} v(n)r_(n)<\sum_{n\leq d} w(n)r_(n)$. It is easy to see that $\prec$ has the same order type as $\mathbb{N}$ with the usual order. Let $\Phi:[\mathbb{N}]^\mathbb{N}\rightarrow \mathcal{T}_d^{inj}$ be defined as follows. If $v\in\mathbb{N}^d$ is the $k$th element of $\mathbb{N}^d$ when ordered by $\prec$, then let $\Phi(x)(v):=x_k$. It is clear that $\Phi$ is injective. To see that $Im(\Phi)$ is indeed forward invariant, notice that the table $\Phi(x)$ contains exactly the elements of $x$, with the enumeration given by $\prec$. Since $\prec$ has the property that the order of $v$ and $w$ only depends on $v-w$, we get that $D_n^d(\Phi(x))$ is the $\Phi$-image of $\{D_n^d(\Phi(x))(v):v\in \mathbb{N}^d\}$.
	
	\begin{example}\label{ex.tables}
		Fix $d\in \mathbb{N}\cup \infty$. By the construction described above, we get that the family $\{\Phi^{-1}\circ D_n^d\circ \Phi: n\leq d\}$ consists of $d$ freely commuting internal functions.
	\end{example}

	\subsection{Countable examples}
	It is easy to see that if $f$ and $g$ are locally countable freely commuting Borel functions generate a measure hyperfinite (in fact, Borel amenable) equivalence relation: indeed, for each $x$ and $i$ the uniform measures $\mu^i_x$ on the set $((f^k g^j)(x))_{k,j \leq i}$ witness Borel amenability. Hence, if we could construct two such, freely commuting functions which fail Proposition \ref{p:partition}, we could separate measure hyperfiniteness from hyperfiniteness. In this section, we present two potential candidates. 
	
	\noindent{{\sc Example 1.}} A natural modification of the $S,A$-example above is the following. Let $\equiv_T$ stand for Turing equivalence and define \[Z=\{x\in [\N]^\N:\forall i \ A^i(x)\equiv_T x\}.\]
	\begin{proposition}
		$Z$ is (forward) closed under $S$ and $A$. Hence, $\restriction{G_{A,S}}{Z}$ is locally countable and generated by two countable freely commuting functions. 
	\end{proposition}
	\begin{proof}
		Closedness under $A$ is obvious from the definition. To see that it is closed under $S$ as well, note that if $x \in Z$ then for any $i$ we have
		\[A^{i}(S(x))=S(A^{i}(x))\equiv_T A^i(x)\equiv_T x \equiv_T S(x).\]
	\end{proof}
	
	\noindent{\sc Example 2.} One could wonder, if there is a natural $2$-dimensional generalization of the shift. Our suggestion is the following, which is interesting on its own. 
	
	\begin{definition}
		We say that a set $x$ is a \emph{commutative double ordinal (CDO)} if
		
		\begin{enumerate}
			
			\item every element of $x$ is of the form $(y,i)$, where $i \in 2$ and $y$ is a CDO,
			\item for any $i \in 2$, if $(y,i) \in x $ and $(z,1-i) \in y$ then there is a unique $w$ with $(w,1-i) \in x$ and $(z,i) \in w$. 
		\end{enumerate}
		
		If $x,y$ are CDOs we write $\arr{x}{y}{i}$ for $(x,i) \in y$.
	\end{definition}
	Note that $\emptyset$ is a CDO. Let $D$ be the collection of hereditarily finite CDOs. Define a Borel graph $G_{r,c}$ as follows.
	
	\begin{definition}
		Let $V(G_{r,c})$ be the collection of $x:\N^2 \to D$ maps such that $\forall (n, m)  \in \N^2$ we have
		\[\arr{x(n,m)}{x(n+1,m)}{0},\]
		and 
		\[\arr{x(n,m)}{x(n,m+1)}{1}.\]
		Let $G_{r,c}$ be the graph of the $\N^2$ action on $V(G_{r,c})$ in the natural way (i.e., erasing the first row/column), call these maps $r$ and $c$.
	\end{definition}
	\begin{proposition}
		The maps $r,c$ are finite-to-$1$. Hence $G_{r,c}$ is locally finite and generated by two commuting functions.
	\end{proposition}
	\begin{proof}
		By symmetry, it suffices to check this for $r$. Now, if $x \in r^{-1}(y)$, then by the second property of CDOs, given $x(0,0)$, there is a unique way of determining $x(i,0)$ for all $i>0$. Since there are only finitely many possible $x(0,0)$ by hereditary finiteness, this shows the claim.
		
	\end{proof}

	\DeclareEmphSequence{\itshape, \upshape}

	\bibliographystyle{alpha}
	\bibliography{ref}

\newcommand{\etalchar}[1]{$^{#1}$}
\begin{thebibliography}{GMRS26}

\bibitem[BY25]{BY25}
Anton Bernshteyn and Jing Yu.
\newblock Large-scale geometry of {Borel} graphs of polynomial growth.
\newblock {\em Advances in Mathematics}, 473:110290, 2025.

\bibitem[CJM{\etalchar{+}}23]{AsymptoticDim}
Clinton~T. Conley, Steve Jackson, Andrew~S. Marks, Brandon Seward, and Robin
  Tucker-Drob.
\newblock Borel asymptotic dimension and hyperfinite equivalence relations.
\newblock {\em Duke Math. J.}, 172(16):3175--3226, 2023.

\bibitem[DJK94]{doughertyjacksonkechris}
Randall Dougherty, Steve Jackson, and Alexander~S. Kechris.
\newblock The structure of hyperfinite {B}orel equivalence relations.
\newblock {\em Trans. Amer. Math. Soc.}, 341(1):193--225, 1994.

\bibitem[FM77]{FM77}
Jacob Feldman and Calvin~C. Moore.
\newblock Ergodic equivalence relations, cohomology, and von {Neumann}
  algebras. {I}.
\newblock {\em Transactions of the American Mathematical Society},
  234(2):289--324, 1977.

\bibitem[Gab00]{gaboriau}
Damien Gaboriau.
\newblock Co\^{u}t des relations d'\'{e}quivalence et des groupes.
\newblock {\em Invent. Math.}, 139(1):41--98, 2000.

\bibitem[GH24]{grebik2024complexity}
Jan Greb{\'\i}k and Cecelia Higgins.
\newblock Complexity of finite borel asymptotic dimension.
\newblock {\em arXiv:2411.08797}, 2024.

\bibitem[GHZ26]{GHZ26}
Su~Gao, Xiangxi Hu, and Jie Zou.
\newblock {Borel} graphs generated by commuting functions, 2026.
\newblock arXiv:2608.15422.

\bibitem[GJ15]{GaoJackson}
Su~Gao and Steve Jackson.
\newblock Countable abelian group actions and hyperfinite equivalence
  relations.
\newblock {\em Inventiones Math.}, 201(1):309--383, 2015.

\bibitem[GMRS26]{GMRS26}
Jan Greb{\'i}k, Andrew Marks, V{\'a}clav Rozho{\v{n}}, and Forte Shinko.
\newblock {Borel} dimension growth and hyperfiniteness, 2026.
\newblock arXiv:2608.22565.

\bibitem[GS19]{GaboriauSeward2019}
Damien Gaboriau and Brandon Seward.
\newblock Cost, {$\ell^2$}-{Betti} numbers and the sofic entropy of some
  algebraic actions.
\newblock {\em Journal d'Analyse Math{\'e}matique}, 139(1):1--65, 2019.

\bibitem[Har12]{Hart12}
Robert Hart.
\newblock {\em A Non-commutative {$*$}-Algebra of {Borel} Functions}.
\newblock PhD thesis, University of Ottawa, 2012.

\bibitem[Hat02]{hatcher2002algebraic}
Allen Hatcher.
\newblock {\em Algebraic Topology}.
\newblock Cambridge University Press, Cambridge, 2002.

\bibitem[Kec24]{kechris2024theory}
Alexander~S Kechris.
\newblock {\em The theory of countable Borel equivalence relations}.
\newblock Cambridge University Press, 2024.

\bibitem[Sch26]{Schneider26}
Scott Schneider.
\newblock {Borel} combinatorics of {$\mathbb{N}^{\ell}$}-shift actions and
  hypersmooth equivalence relations, 2026.
\newblock arXiv:2611.20267.

\bibitem[SWY26]{SWY26}
Forte Shinko, Felix Weilacher, and Jing Yu.
\newblock Hyperfiniteness of bounded-to-one actions of commutative monoids,
  2026.
\newblock arXiv:2608.18439.

\bibitem[TTD25]{tserunyan2025radon}
Anush Tserunyan and Robin Tucker-Drob.
\newblock The {R}adon--{N}ikodym topography of acyclic measured graphs.
\newblock {\em arXiv preprint arXiv:2512.24741}, 2025.

\bibitem[TV21]{todorvcevic2021complexity}
Stevo Todor{\v{c}}evi{\'c} and Zolt{\'a}n Vidny{\'a}nszky.
\newblock A complexity problem for {B}orel graphs.
\newblock {\em Invent. Math.}, 226:225–249, 2021.

\bibitem[Wan26]{wang}
Ruijun Wang.
\newblock Commuting maps and commutative monoid shifts above e1.
\newblock {\em arXiv preprint arXiv:2612.00611}, 2026.

\end{thebibliography}

\end{document}